\documentclass[12pt]{article}
\usepackage{amsfonts,amsmath, amssymb, amsthm}
\usepackage{mathtools}

\newcommand{\mcq}{\mathcal Q}

\newtheorem{thm}{Theorem}[section]
\theoremstyle{definition}

\newtheorem{lem}{Lemma}[section]
  
\newtheorem{prop}{Proposition}[section]

\newtheorem{rem}{Remark}[section]
\numberwithin{equation}{section}

\providecommand{\func}[1]{\operatorname{#1}}

\begin{document}

\title{Minimal Kernel Conditions for Full-Range $L^p$ Boundedness of
Marcinkiewicz Integrals}
\author{
  Laith Hawawsheh\textsuperscript{1}, 
  Ahmad Al-Salman\textsuperscript{2}, 
  and Yibiao Pan\textsuperscript{3}
}
\date{\empty}
\maketitle

\vspace{-1.5em}
\begin{center}
  \footnotesize
  \textsuperscript{1}School of Computing, German Jordanian University, Amman, Jordan, Email: \texttt{Laith.hawawsheh@gju.edu.jo}\\[0.5em]
  \textsuperscript{2}Department of Mathematics, Yarmouk University, Irbid, Jordan, Email: \texttt{alsalman@yu.edu.jo}\\[0.5em]
  \textsuperscript{3}Department of Mathematics, University of Pittsburgh, Pittsburgh, PA, USA, Email: \texttt{yibiao@pitt.edu}
\end{center}
\vspace{1em}

\begin{abstract}
\sloppy
Let $\mu_{\Omega,h}$ denote the Marcinkiewicz integral on $\mathbb{R}^n$
associated with a homogeneous kernel $\Omega$ of degree zero with mean value
zero on $\mathbb{S}^{n-1}$ and a radial component $h$. Various $L^p$
boundedness results have been known under conditions of the types $\Omega
\in L(\log L)^\alpha (\mathbb{S}^{n-1})$ and $\sup_{R>0} R^{-1} \int_0^R
|h(t)|^\gamma dt < \infty$, but a complete understanding of what it takes
exactly to ensure the $L^p$ boundedness of $\mu_{\Omega,h}$ for the entire
range $1<p< \infty$ has remained elusive.

In this paper, we show that $\mu_{\Omega,h}$ is bounded for $1<p< \infty$
when $\alpha\gamma \ge 1$. We also establish the sharpness of this condition
on $(\alpha, \gamma)$ by constructing a counterexample for $\alpha\gamma < 1$%
. Finally, we extend the full-range boundedness result to Marcinkiewicz
integrals $M^\rho_{P,\Omega,h}$ associated with polynomial mappings $P$ in
the Fan--Pan class $F(n,m)$ and complex parameter $\rho$ with $\func{Re}%
\rho>0$, of which the Euclidean result represents the special case $P(u)=u$, 
$\rho=1$.
\end{abstract}

\let\thefootnote\relax\footnote{\hspace{-.25in}\textit{2020 Mathematics
Subject Classification:} Primary 42B20; Secondary 42B15, 42B25. \newline
}

\vspace{.1in}

\section{Introduction}

\label{sec:intro}

Let $n\geq2$ and let $\sigma$ denote the normalized surface measure on the
unit sphere $\mathbb{S}^{n-1}\subset\mathbb{R}^n$. For a function $\Omega\in
L^1(\mathbb{S}^{n-1})$, homogeneous of degree zero on $\mathbb{R}%
^n\setminus\{0\}$ and satisfying the cancellation condition 
\begin{equation}  \label{meanzero}
\int_{\mathbb{S}^{n-1}}\Omega(\theta)\,\mathrm{d}\sigma(\theta)=0,
\end{equation}
and for a suitable radial function $h$ on $(0,\infty)$, the Marcinkiewicz
integral operator $\mu_{\Omega,h}$, a classical object in harmonic analysis,
is defined by 
\begin{equation*}
\mu_{\Omega,h}f(x)=\left(\int_0^\infty\left|\int_{|y|\leq t}f(x-y)\,\frac{%
\Omega(y)h(|y|)}{|y|^{n-1}}\,\mathrm{d}y\right|^2\frac{\mathrm{d}t}{t^3}%
\right)^{1/2}, 
\end{equation*}
initially for test functions.

Beginning with Stein \cite{St1}, these operators and numerous types of their
extensions have been extensively studied by many authors. Since the main
focus of this paper is the search for an optimal set of conditions that
guarantees the $L^p$ boundedness of $\mu_{\Omega,h}$ for the full range $%
1<p<\infty$, we will mention just a few previous results that are most
directly connected to our current investigation. For a sampling of the
broader literature on this subject, see \cite{BCP}-\cite{DXY}, \cite{FS}, 
\cite{HQ}-\cite{Liu}, \cite{SakY}-\cite{WW}, which is by no means an
exhaustive list.

For $\alpha\in\mathbb{R}$, the Orlicz-type class $L(\log L)^{\alpha}(\mathbb{%
S}^{n-1})$ consists of those $\Omega$ for which 
\begin{equation*}
\|\Omega\|_{L(\log L)^{\alpha}(\mathbb{S}^{n-1})} =\int_{\mathbb{S}%
^{n-1}}|\Omega(\theta)|\,\bigl[\log(2+|\Omega(\theta)|)\bigr]^{\alpha}\,%
\mathrm{d}\sigma(\theta)<\infty . 
\end{equation*}

When $h \equiv 1$, the $L^p$ boundedness of $\mu_{\Omega, 1}$ is known to
hold under the condition $\Omega \in L(\log L)^{1/2}$ for all $1 < p < \infty
$ and the exponent $1/2$ is sharp.

\begin{thm}
\label{Th001} (\cite{AACP}\cite{Wa}) Suppose that  $\Omega \in L(\log L)^{1/2}(\mathbb{S}^{n-1})$ and $\Omega $ satisfies (\ref%
{meanzero}) . Then $\mu
_{\Omega ,1}$ is bounded on $L^{p}(\mathbb{R}^{n})$ for all $1<p<\infty $.
Additionally, for every $\varepsilon >0$, there exists an $\Omega
_{\varepsilon }\in L(\log L)^{1/2-\varepsilon }(\mathbb{S}^{n-1})$ which
satisfies (\ref{meanzero}) such that $\mu _{\Omega _{\varepsilon },1}$ is
not bounded  on $L^{2}(\mathbb{R}^{n})$.
\end{thm}

Marcinkiewicz integrals with non-trivial radial components $h$, such as $h
\in L^\infty$, were studied in \cite{DFP} and \cite{DLY}, among others. A
wider and more natural class of radial functions which first appeared in the
study of singular Radon transforms in \cite{FP} is given by $h(|x|)$ where $%
h: \mathbb{R}_{+} \to \mathbb{C}$ satisfies 
\begin{equation}  \label{deltagamma}
\sup_{R>0}\frac{1}{R}\int_0^R |h(t)|^\gamma dt < \infty
\end{equation}
for some $\gamma > 1$. Letting $\Delta_\gamma(\mathbb{R}_{+})$ denote the
functions that satisfy (\ref{deltagamma}) for a given $\gamma$, one easily
sees that 
\begin{equation}  \label{inclusion}
L^\infty(\mathbb{R}_{+}) \subsetneq \Delta_{\gamma_2}(\mathbb{R}_{+})
\subsetneq \Delta_{\gamma_1}(\mathbb{R}_{+})
\end{equation}
when $\gamma_2 > \gamma_1$. By combining Theorem 2.3(a) and Theorem 2.4(a)
of \cite{AQP}, the following is known:

\begin{thm}
\label{Th002} (\cite{AQP}) Suppose that $\Omega$ satisfies (\ref{meanzero}), 
$\Omega \in L(\log L)^{1/2}(\mathbb{S}^{n-1})$, and $h \in \Delta_\gamma(%
\mathbb{R}_{+})$ for some $\gamma > 1$. Then $\mu_{\Omega, h}$ is bounded on 
$L^p(\mathbb{R}^n)$ for all $p$ satisfying 
\begin{equation}  \label{prange}
1+\frac{\max\{0, \, 2-\gamma\}}{3\gamma -2} < p < \infty.
\end{equation}
\end{thm}

One sees immediately that, when $\Omega \in L(\log L)^{1/2}(\mathbb{S}^{n-1})
$ and $h \in \Delta_\gamma(\mathbb{R}_{+})$  for any $\gamma \ge 2$, the $L^p
$ boundedness of  $\mu_{\Omega, h}$ holds for all \(1<p<\infty\). It is equally clear that, as seen in (\ref{prange}),  under $\Omega
\in L(\log L)^{1/2}(\mathbb{S}^{n-1})$ and $h \in \Delta_\gamma(\mathbb{R}%
_{+})$ for a $\gamma \in (1, \, 2)$,  Theorem \ref{Th002} does not deliver
the  $L^p$ boundedness of  $\mu_{\Omega, h}$ for the full range $1<p< \infty$%
.

The first among several unanswered questions is whether the range given in (%
\ref{prange}) is sharp. We shall provide an answer to this question in the
affirmative below:

\begin{thm}
\label{Th003} For every pair $(\gamma ,\,p)$ that satisfies $1<\gamma <2$
and 
\begin{equation*}
1<p<1+\frac{2-\gamma }{3\gamma -2},
\end{equation*}%
there exist an $\Omega \in L(\log L)^{1/2}(\mathbb{S}^{1})$ and an $h\in
\Delta _{\gamma }(\mathbb{R}_{+})$ such that $\mu _{\Omega ,h}$ is not
bounded  on $L^{p}(\mathbb{R}^{2})$.
\end{thm}

This naturally leads to another, perhaps even deeper, question: when $h \in
\Delta_\gamma(\mathbb{R}_{+})$ for a $\gamma \in (1, \, 2)$, what exact
condition on $\Omega$ within the hierarchy of Orlicz spaces $L(\log
L)^\alpha(\mathbb{S}^{n-1})$ ensures the full-range $L^p$ boundedness of $%
\mu_{\Omega,h}$? Our next theorem provides an answer.

\begin{thm}
\label{Th004} Let $\alpha \in \mathbb{R}$ and $\gamma \in (1, \, 2)$.

\noindent (i) If $\alpha\gamma \ge 1$, then for all $\Omega \in L(\log
L)^{\alpha}(\mathbb{S}^{n-1})$ that satisfy (\ref{meanzero}) and all $h \in
\Delta_\gamma(\mathbb{R}_{+})$, $\mu_{\Omega, h}$ is bounded on $L^p(\mathbb{%
R}^n)$ for all $1 < p < \infty$.

\noindent (ii) If $\alpha \gamma <1$, for every $p\in (1,\,(\max \{\alpha
,0\}+1/\gamma ^{\prime })^{-1})$, there exist an $\Omega \in L(\log
L)^{\alpha }(\mathbb{S}^{1})$ that satisfies (\ref{meanzero}) and an $h\in
\Delta _{\gamma }(\mathbb{R}_{+})$ such that $\mu _{\Omega ,h}$ is not
bounded  on $L^{p}(\mathbb{R}^{2})$.
\end{thm}

We next consider the wider class of parametric Marcinkiewicz integrals
associated with polynomial mappings. Let $\rho \in \mathbb{C}_{+}=\{z\in 
\mathbb{C}:\,\text{Re}(z)>0\}$ and $P=(P_{1},\ldots ,P_{m}):\mathbb{R}%
^{n}\rightarrow \mathbb{R}^{m}$ be a polynomial mapping where each $P_{j}$
is a polynomial with real coefficients. The parametric Marcinkiewicz
integral operator associated with $\Omega $, $h$, $\rho $ and $P$ is given
by 
\begin{equation}
M_{P,\Omega ,h}^{\rho }f(x)=\left( \int_{0}^{\infty }\left\vert t^{-\rho
}\int_{|y|\leq t}f(x-P(y))\,\frac{\Omega (y)h(|y|)}{|y|^{n-\rho }}\,\mathrm{d%
}y\right\vert ^{2}\frac{\mathrm{d}t}{t}\right) ^{1/2},  \label{parami}
\end{equation}%
initially, for $f\in \mathcal{S}(\mathbb{R}^{m})$, where $\mathcal{S}(%
\mathbb{R}^{m})$ denotes the space of Schwartz functions on $\mathbb{R}^{m}$%
. To state our results regarding $M_{P,\Omega ,h}^{\rho }$, we first recall
the class of polynomial mappings $F(n,m)$ introduced in \cite{FP}.

For $\ell\geq1$, let $V_{n,\ell}$ denote the space of real-valued
homogeneous polynomials of degree $\ell$ on $\mathbb{R}^n$, and set 
\begin{equation*}
F_{n,m,\ell} = \left\{ (Q_1,\ldots,Q_m)\in(V_{n,\ell})^m: |x|^\ell\notin 
\func{span}\{Q_1,\ldots,Q_m\} \right\}, 
\end{equation*}
while 
\begin{equation*}
F_{n,m,0}=\mathbb{R}^m. 
\end{equation*}
Then 
\begin{equation*}
F(n,m) := \left\{ \sum_{\ell=0}^{N}Q^\ell: N\geq0,\quad Q^\ell\in
F_{n,m,\ell},\quad 0\leq\ell\leq N \right\}. 
\end{equation*}
For odd $\ell$, 
\begin{equation*}
F_{n,m,\ell}=(V_{n,\ell})^m. 
\end{equation*}
In particular, every odd polynomial mapping belongs to $F(n,m)$.

For polynomial mappings in $F(n,m)$, we have the following $L^p$ bounds for
all $p$ satisfying $1< p<\infty$.

\begin{thm}
\label{Th005}  Suppose that $P\in F(n,m)$, $1<\gamma\leq2$,  $%
h\in\Delta_\gamma(\mathbb{R}_+)$, and $\Omega$ satisfies (\ref{meanzero}).
If  $\displaystyle{\  \Omega\in  L(\log L)^{1/\gamma}(\mathbb{S}^{n-1})  }$,
then for every  $1<p<\infty$, there  exists a $C_p > 0$ such that  
\begin{equation}  \label{mainestimate}
\|M^\rho_{P,\Omega,h}f\|_{L^p(\mathbb{R}^m)} \leq C_{p} \left(
1+\|\Omega\|_{L(\log L)^{1/\gamma}} \right) \|h\|_{\Delta_\gamma} \|f\|_{L^p(%
\mathbb{R}^m)}
\end{equation}
for $f\in\mathcal{S}(\mathbb{R}^m)$. Generally the constant $C_p$, aside
from its dependence on $p$, may also depend on $\func{Re}(\rho)$, $\gamma$
and $P$. If the mapping $P$ is odd, then any dependence of $C_p$ on $P$ is
purely on the degree of $P$, not its coefficients.

The exponent $1/\gamma$ is best possible, in light of Theorem \ref{Th004}%
(ii) (Theorem \ref{Th001} for the case $\gamma=2$). 
\end{thm}

The degree of $P$ referred to above is $\deg(P) :=  \max\{\deg(P_j): \, 1
\le j \le m\}$.  The $\|h\|_{\Delta_\gamma}$ that appeared in (\ref%
{mainestimate}) is given by  
\begin{equation*}
\|h\|_{\Delta_\gamma} =  \sup_{R>0}\bigg(\frac{1}{R}\int_0^R |h(t)|^\gamma dt%
\bigg)^{1/\gamma}.
\end{equation*}
Clearly 
\begin{equation*}
\|h\|_{\Delta_\gamma} \approx \sup_{k\in\mathbb{Z}} \left(
\int_{2^k}^{2^{k+1}}|h(t)|^\gamma\,\frac{\mathrm{d}t}{t} \right)^{1/\gamma}. 
\end{equation*}
Thus, we may treat the above quantities as the same whenever it doesn't
cause confusion. Also, $\func{Im}(\rho)$ doesn't affect the proofs in any
essential way (e.g. $t^{i\func{Im}(\rho)}$ can be absorbed into $h(t)$
without affecting the modulus), the dependence of any constants on $\rho$
should be interpreted as dependence on $\func{Re}(\rho)$. Throughout, $\func{%
Re}(\rho)$ will be denoted by $\varsigma$.

It should be noted that when $\gamma =2$, $1 < p < \infty$,  (\ref%
{mainestimate}) is known to be true without the restriction $P \in F(n,m)$
(see Theorem 2.3(a) in \cite{AQP}).

When $\rho = 1$ and $P(y) = y$, we recover $\mu_{\Omega, h}$ from $%
M^\rho_{P,\Omega,h}$. We will establish (\ref{mainestimate}) in Section 3
which will yield Part(i) of Theorem \ref{Th004} as a consequence. Section 2
contains the proof of Theorem \ref{Th003}, in which a pair of $\Omega$ and $h
$ will be constructed. In Section 4, we prove Part (ii) of Theorem \ref%
{Th004} by adapting the construction of Section 2.

\vspace{.1in}

\section{Proof of Theorem \protect\ref{Th003}}

Constructions showing the failure of $L^p$ boundedness for a range of $p$ have a long history; see, for example, \cite{Wa} for $\mu_{\Omega,1}$ and \cite{GHR}, \cite{Hon} for singular integrals, among others. Our setting, however, presents difficulties of its own: the radial class $\Delta_\gamma$, the Orlicz condition on $\Omega$ and the square function in $t$ interact in a delicate way. Because of these subtleties, we lay out the entire construction carefully and in full detail.

Throughout this section, let $1<\gamma<2$ and $1<p<1+ \frac{2-\gamma}{%
3\gamma -2}$, and  suppose that  
\begin{equation}
\delta := \frac1\gamma+\frac1p-\frac32 = \left( \frac1p-\frac12 \right) -
\frac1{\gamma^{\prime }} > 0, \qquad \gamma^{\prime }=\frac{\gamma}{\gamma-1}%
.  \label{eq:1.1}
\end{equation}

We identify $\mathbb{S}^1$ with  
\begin{equation*}
\{\theta\coloneqq
(\cos\phi,\sin\phi):  0\leq\phi<2\pi  \},  
\end{equation*}
and use normalized surface measure.

\begin{thm}
\label{thm:strong-sharpness-plane}  There exist a homogeneous measurable
function $\Omega$  and a nonnegative measurable function $h$  such that  
\begin{equation*}
\int_{\mathbb{S}^1}  \Omega(\theta)\,\mathrm{d}\sigma(\theta)=0,  \qquad 
\Omega\in L(\log L)^{1/2}(\mathbb{S}^1),  \qquad  h\in\Delta_\gamma(\mathbb{R%
}_+),  
\end{equation*}
and the Marcinkiewicz integral operator  $\mu_{\Omega,h}$ is not bounded on  
$L^p(\mathbb{R}^2)$. More precisely, for every $A>0$, there exists  $f_A\in
C^\infty_c(\mathbb{R}^2)$ such that  
\begin{equation*}
\|\mu_{\Omega,h}f_A\|_{L^p(\mathbb{R}^2)}  >  A\|f_A\|_{L^p(\mathbb{R}^2)}.  
\end{equation*}
\end{thm}

We begin by fixing all parameters  that will be used in the construction.

\begin{lem}
\label{lem:parameter-sequences} Let $Q=1000$. Choose a real number $M$
satisfying 
\begin{equation}
M>\frac{1}{\delta }.  \label{eq:1.2}
\end{equation}%
For every integer $\nu \geq 1$, define 
\begin{equation}
c_{\nu }=2^{-\nu },\qquad m_{\nu }=\left\lceil 2^{M\nu }\right\rceil ,\qquad
a_{\nu }=\frac{1}{100m_{\nu }}.  \label{eq:1.3}
\end{equation}%
Then 
\begin{equation}
\sum_{\nu =1}^{\infty }c_{\nu }<\infty ,\qquad c_{\nu }m_{\nu }^{\delta
}\longrightarrow \infty ,\qquad c_{\nu }m_{\nu }^{1/2}\longrightarrow \infty
.  \label{eq:1.4}
\end{equation}%
For $\nu \geq 1$, put 
\begin{equation}
\beta _{\nu }=2^{-\nu },\qquad v_{\nu }=(\cos \beta _{\nu },\sin \beta _{\nu
}),\qquad v_{\nu }^{\perp }=(-\sin \beta _{\nu },\cos \beta _{\nu }).
\label{eq:1.5}
\end{equation}%
Also define 
\begin{equation}
\varepsilon _{\nu }=2^{-\nu -20}Q^{-m_{\nu }},\qquad L_{\nu }=\log \left( 2+%
\frac{\pi }{\varepsilon _{\nu }}\right) .  \label{eq:1.6}
\end{equation}%
Let 
\begin{equation}
C_{\nu }^{+}=\left\{ (\cos \phi ,\sin \phi ):|\phi -\beta _{\nu
}|<\varepsilon _{\nu }\right\} ,\qquad C_{\nu }^{-}=-C_{\nu }^{+}.
\label{eq:1.7}
\end{equation}%
The family $\{C_{\nu }^{+},C_{\nu }^{-}:\nu \geq 1\}$ consists of pairwise
disjoint arcs. Moreover, for every fixed $\nu \geq 1$, 
\begin{equation}
|\theta \cdot v_{\nu }^{\perp }|\geq 2^{-\nu -3}  \label{eq:1.8}
\end{equation}%
whenever $\theta \in C_{\mu }^{+}\cup C_{\mu }^{-},\mu \neq \nu .$
Furthermore, on $C_{\nu }^{+}\cup C_{\nu }^{-}$, one has 
\begin{align}
|\theta \cdot v_{\nu }^{\perp }|& \leq \varepsilon _{\nu },  \label{eq:1.9}
\\
0\leq 1-\theta \cdot v_{\nu }& \leq \frac{\varepsilon _{\nu }^{2}}{2},\qquad
\theta \in C_{\nu }^{+},  \label{eq:1.10} \\
0\leq 1+\theta \cdot v_{\nu }& \leq \frac{\varepsilon _{\nu }^{2}}{2},\qquad
\theta \in C_{\nu }^{-}.  \label{eq:1.11}
\end{align}%
Finally, 
\begin{equation}
Q^{m_{\nu }}\varepsilon _{\nu }=2^{-\nu -20},\qquad Q^{m_{\nu }}\varepsilon
_{\nu }^{2}\leq \frac{a_{\nu }}{100},  \label{eq:1.12}
\end{equation}%
and there exists a constant $C_{Q}>0$, independent of $\nu $, such that 
\begin{equation}
m_{\nu }\log Q\leq L_{\nu }\leq C_{Q}m_{\nu }.  \label{eq:1.13}
\end{equation}
\end{lem}

\begin{proof}
		Since \(c_\nu=2^{-\nu}\), we immediately have
		\[
		\sum_{\nu=1}^\infty c_\nu
		=
		\sum_{\nu=1}^\infty2^{-\nu}
		=
		1.
		\]
		Also, \(m_\nu\geq2^{M\nu}\), and therefore
		\[
		c_\nu m_\nu^\delta
		\geq
		2^{-\nu}2^{M\delta\nu}
		=
		2^{(M\delta-1)\nu}.
		\]
		By \eqref{eq:1.2}, \(M\delta>1\). Consequently,
		\[
		c_\nu m_\nu^\delta\longrightarrow\infty.
		\]
		Similarly, the fact that \(M>2\) and 
		\[
		c_\nu m_\nu^{1/2}
		\geq
		2^{-\nu}2^{M\nu/2}
		=
		2^{(M/2-1)\nu},
		\]
		completes the proof of \eqref{eq:1.4}.
		
		Suppose 
		that \(\mu>\nu\). Then
		\begin{equation}
			\beta_\nu-\beta_\mu
			=
			2^{-\nu}-2^{-\mu}
			\geq
			2^{-\nu-1}.
			\label{eq:1.14}
		\end{equation}
		Moreover,
		\[
		\varepsilon_\nu+\varepsilon_\mu
		\leq
		2^{-\nu-20}+2^{-\mu-20}
		<
		2^{-\nu-1}.
		\]
		Thus \(C_\nu^+\cap C_\mu^+=\varnothing\).
		Hence the arcs \(C_\nu^+\) are pairwise
		disjoint. Since \(C_\nu^-=-C_\nu^+\), the arcs \(C_\nu^-\) are
		also pairwise disjoint. Finally, no positive arc intersects any negative arc, since the centers of a positive arc
		and a negative arc differ by an angle of at least
		\(\pi-\frac12\), whereas every \(\varepsilon_\nu<2^{-20}\).
		
		Fix now \(\nu\geq1\), let \(\mu\neq\nu\), and suppose first that
		\(\theta\in C_\mu^+\). Write
		\[
		\theta=(\cos\phi,\sin\phi),
		\qquad
		|\phi-\beta_\mu|<\varepsilon_\mu.
		\]
		If \(\mu>\nu\), Then by \eqref{eq:1.14},
		\begin{align*}
			|\phi-\beta_\nu|
			&\geq
			|\beta_\mu-\beta_\nu|
			-
			|\phi-\beta_\mu|\\
			&>
			2^{-\nu-1}
			-
			\varepsilon_\mu\\
			&\geq
			2^{-\nu-1}
			-
			2^{-\nu-21}\\
			&>
			2^{-\nu-2}.
		\end{align*}
		If \(\mu<\nu\), then
		\[
		\beta_\mu-\beta_\nu
		\geq
		2^{-\mu-1}.
		\]
		Hence,
		\begin{align*}
			|\phi-\beta_\nu|
			&>
			2^{-\mu-1}
			-
			2^{-\mu-20}\\
			&>
			2^{-\mu-2}\\
			&\geq
			2^{-\nu-1}
			>
			2^{-\nu-2}.
		\end{align*}
		In either case, we have 
		\[
		|\phi-\beta_\nu|>2^{-\nu-2}.
		\]
		Since \(|\phi-\beta_\nu|<1\), using the fact that
		\[
		|\sin s|\geq\frac{|s|}{2},
		\qquad
		|s|\leq1,
		\]
		we obtain
		\[
		|\theta\cdot v_\nu^\perp|
		=
		|\sin(\phi-\beta_\nu)|
		\geq
		2^{-\nu-3}.
		\]
		If \(\theta\in C_\mu^-\), then \(-\theta\in C_\mu^+\), and
		\[
		|\theta\cdot v_\nu^\perp|
		=
		|(-\theta)\cdot v_\nu^\perp|.
		\]
		Thus \eqref{eq:1.8} follows.
		
		Next, let \(\theta\in C_\nu^+\cup C_\nu^- \). Then \eqref{eq:1.9} follows by noticing that
		\[
		|-\theta\cdot v_\nu^\perp|=|\theta\cdot v_\nu^\perp|
		=
		|\sin(\phi-\beta_\nu)|
		\leq |\phi-\beta_\nu|<\varepsilon_\nu.
		\]
		Equations \eqref{eq:1.10} and \eqref{eq:1.11} follow immediately from the facts that \(|\theta\cdot v_\nu|\leq 1\), \(C_\nu^- = - C_\nu^+\) and \(1-\cos s\leq
		\frac{s^2}{2}\).
		
		The first identity in \eqref{eq:1.12} follows directly from
		\eqref{eq:1.6}. Since \(Q^{m_\nu}\geq m_\nu\), it follows that
		\[
		Q^{m_\nu}\varepsilon_\nu^2
		=
		2^{-2\nu-40}Q^{-m_\nu}\leq
		\frac{2^{-2\nu-40}}{m_\nu}
		\leq
		\frac1{10000m_\nu}
		=
		\frac{a_\nu}{100}.
		\]
		This proves \eqref{eq:1.12}.
		
		Finally, by \eqref{eq:1.6},
		\[
		\frac{\pi}{\varepsilon_\nu}
		=
		\pi 2^{\nu+20}Q^{m_\nu}.
		\]
		Therefore,
		\[
		L_\nu
		=
		\log\left(
		2+\pi2^{\nu+20}Q^{m_\nu}
		\right)
		\geq
		\log(Q^{m_\nu})
		=
		m_\nu\log Q.
		\]
		Since \(M>2\), we have \(m_\nu\geq\nu\). Also,
		\[
		2+\pi2^{\nu+20}Q^{m_\nu}
		\leq
		(2+\pi)2^{\nu+20}Q^{m_\nu}.
		\]
		Consequently,
		\begin{align*}
			L_\nu
			&\leq
			\log(2+\pi)
			+
			(\nu+20)\log2
			+
			m_\nu\log Q\\
			&\leq
			\left[
			\log(2+\pi)
			+
			21\log2
			+
			\log Q
			\right]m_\nu.
		\end{align*}
		Thus \eqref{eq:1.13} holds with
		\[
		C_Q
		=
		\log(2+\pi)+21\log2+\log Q.
		\]
		The proof is complete.
	\end{proof} 
We next construct the angular kernel that will be used throughout the proof.

\begin{lem}
\label{lem:fixed-angular-kernel} For every integer $\nu \geq 1$, define 
\begin{equation}
\omega _{\nu }(\theta )=\frac{\pi }{2\varepsilon _{\nu }\sqrt{L_{\nu }}}%
\left( \mathbf{1}_{C_{\nu }^{+}}(\theta )-\mathbf{1}_{C_{\nu }^{-}}(\theta
)\right) ,\qquad \theta \in \mathbb{S}^{1}.  \label{eq:1.15}
\end{equation}%
Let 
\begin{equation}
\Omega (\theta )=\sum_{\nu =1}^{\infty }c_{\nu }\omega _{\nu }(\theta
),\qquad \theta \in \mathbb{S}^{1}.  \label{eq:1.16}
\end{equation}%
Then $\Omega $ is a measurable real-valued function satisfying 
\begin{equation}
\int_{\mathbb{S}^{1}}\Omega (\theta )\,\mathrm{d}\sigma (\theta )=0,
\label{eq:1.17}
\end{equation}%
and 
\begin{equation}
\Vert \Omega \Vert _{L(\log L)^{1/2}(\mathbb{S}^{1})}\leq 1.  \label{eq:1.18}
\end{equation}%
Moreover, 
\begin{equation}
\Vert \Omega \Vert _{L^{1}(\mathbb{S}^{1})}=\sum_{\nu =1}^{\infty }\frac{%
c_{\nu }}{\sqrt{L_{\nu }}}<\infty .  \label{eq:1.19}
\end{equation}%
For every $\nu \geq 1$, one has 
\begin{equation}
\Omega (\theta )=%
\begin{cases}
\displaystyle\frac{\pi c_{\nu }}{2\varepsilon _{\nu }\sqrt{L_{\nu }}}, & 
\theta \in C_{\nu }^{+}, \\[3mm]
\displaystyle-\frac{\pi c_{\nu }}{2\varepsilon _{\nu }\sqrt{L_{\nu }}}, & 
\theta \in C_{\nu }^{-},%
\end{cases}
\label{eq:1.20}
\end{equation}%
and consequently 
\begin{equation}
\int_{C_{\nu }^{+}}\Omega (\theta )\,\mathrm{d}\sigma (\theta )=\frac{c_{\nu
}}{2\sqrt{L_{\nu }}},\qquad \int_{C_{\nu }^{-}}\Omega (\theta )\,\mathrm{d}%
\sigma (\theta )=-\frac{c_{\nu }}{2\sqrt{L_{\nu }}}.  \label{eq:1.21}
\end{equation}
\end{lem}

\begin{proof}
		By Lemma \ref{lem:parameter-sequences}, the arcs
		\[
		\{
		C_\nu^+,C_\nu^-:
		\nu\geq1
		\}
		\]
		are pairwise disjoint. Therefore, for every
		\(\theta\in\mathbb S^1\), at most one term in the series
		\eqref{eq:1.16} is nonzero. In particular, the series defining
		\(\Omega\) is pointwise well defined, and \(\Omega\) is measurable
		and real valued.
		
		Since \(\sigma\) is normalized surface measure on \(\mathbb S^1\),
		we have
		\begin{equation}
			\sigma(C_\nu^+)
			=
			\sigma(C_\nu^-)
			=
			\frac{\varepsilon_\nu}{\pi}.
			\label{eq:1.22}
		\end{equation}
		Hence
		\begin{align}
			\|\omega_\nu\|_{L^1(\mathbb S^1)}
			&=
			2\frac{\varepsilon_\nu}{\pi}
			\frac{\pi}
			{2\varepsilon_\nu\sqrt{L_\nu}}
			\nonumber\\
			&=
			\frac1{\sqrt{L_\nu}}.
			\label{eq:1.23}
		\end{align}
		Since
		\[
		L_\nu
		=
		\log\left(
		2+\frac{\pi}{\varepsilon_\nu}
		\right)
		\geq
		\log2,
		\]
		it follows that
		\[
		\sum_{\nu=1}^{\infty}
		c_\nu
		\|\omega_\nu\|_{L^1(\mathbb S^1)}
		\leq
		\frac1{\sqrt{\log2}}
		\sum_{\nu=1}^{\infty}c_\nu
		<
		\infty.
		\]
		Thus the series in \eqref{eq:1.16} converges absolutely in
		\(L^1(\mathbb S^1)\).
		
		The absolute convergence implies that
		\begin{align*}
			\int_{\mathbb S^1}
			\Omega(\theta)\,\mathrm d\sigma(\theta)
			&=
			\sum_{\nu=1}^{\infty}
			c_\nu
			\int_{\mathbb S^1}
			\omega_\nu(\theta)\,\mathrm d\sigma(\theta)=0.
		\end{align*}
		This proves \eqref{eq:1.17}.
		
		Because the supports of the functions \(\omega_\nu\) are pairwise
		disjoint, we also have
		\begin{align*}
			\|\Omega\|_{L^1(\mathbb S^1)}
			&=
			\sum_{\nu=1}^{\infty}
			c_\nu
			\|\omega_\nu\|_{L^1(\mathbb S^1)}
			=
			\sum_{\nu=1}^{\infty}
			\frac{c_\nu}{\sqrt{L_\nu}}.
		\end{align*}
		This proves \eqref{eq:1.19}.
		
		We now verify the \(L(\log L)^{1/2}\)-condition. On
		\(C_\nu^+\cup C_\nu^-\), one has
		\begin{equation}
			|\Omega(\theta)|
			=
			\frac{\pi c_\nu}
			{2\varepsilon_\nu\sqrt{L_\nu}}.
			\label{eq:1.24}
		\end{equation}
		Since \(0<c_\nu\leq1\) and
		\(
		2\sqrt{L_\nu}
		\geq
		2\sqrt{\log2}
		>
		1,
		\)
		it follows that
		\(
		\frac{\pi c_\nu}
		{2\varepsilon_\nu\sqrt{L_\nu}}
		\leq
		\frac{\pi}{\varepsilon_\nu}.
		\)
		Therefore,
		\begin{equation}
			\log\left(
			2+
			\frac{\pi c_\nu}
			{2\varepsilon_\nu\sqrt{L_\nu}}
			\right)
			\leq
			\log\left(
			2+\frac{\pi}{\varepsilon_\nu}
			\right)
			=
			L_\nu.
			\label{eq:1.25}
		\end{equation}
		
		Using the pairwise disjointness of the angular supports,
		\eqref{eq:1.22}, \eqref{eq:1.24}, and \eqref{eq:1.25}, we obtain
		\begin{align*}
			&\int_{\mathbb S^1}
			|\Omega(\theta)|
			\left[
			\log\bigl(2+|\Omega(\theta)|\bigr)
			\right]^{1/2}
			\,\mathrm d\sigma(\theta)
			\\
			&\quad=
			\sum_{\nu=1}^{\infty}
			2\frac{\varepsilon_\nu}{\pi}
			\frac{\pi c_\nu}
			{2\varepsilon_\nu\sqrt{L_\nu}}
			\left[
			\log\left(
			2+
			\frac{\pi c_\nu}
			{2\varepsilon_\nu\sqrt{L_\nu}}
			\right)
			\right]^{1/2}
			\\
			&\quad\leq
			\sum_{\nu=1}^{\infty}
			\frac{c_\nu}{\sqrt{L_\nu}}
			\sqrt{L_\nu}
			\\
			&\quad=
			\sum_{\nu=1}^{\infty}c_\nu
			=
			1.
		\end{align*}
		This proves \eqref{eq:1.18}.
		
		Finally, because all angular supports are pairwise disjoint,
		\eqref{eq:1.20} follows directly from
		\eqref{eq:1.15}--\eqref{eq:1.16}. Using
		\eqref{eq:1.22}, we obtain
		\[
		\int_{C_\nu^+}
		\Omega(\theta)\,\mathrm d\sigma(\theta)
		=
		\frac{\varepsilon_\nu}{\pi}
		\frac{\pi c_\nu}
		{2\varepsilon_\nu\sqrt{L_\nu}}
		=
		\frac{c_\nu}{2\sqrt{L_\nu}},
		\]
		and similarly
		\[
		\int_{C_\nu^-}
		\Omega(\theta)\,\mathrm d\sigma(\theta)
		=
		-\frac{c_\nu}{2\sqrt{L_\nu}}.
		\]
		This proves \eqref{eq:1.21} and completes the proof.
	\end{proof}	
We next construct the radial function. Let  
\begin{equation}
D = \|\Omega\|_{L^1(\mathbb{S}^1)} = \sum_{\nu=1}^{\infty} \frac{c_\nu}{%
\sqrt{L_\nu}}.  \label{eq:1.26}
\end{equation}
By Lemma \ref{lem:fixed-angular-kernel}, one has $0<D<\infty$.

\begin{lem}
\label{lem:fixed-radial-kernel}  There exists a strictly increasing sequence
\begin{equation*}
\lambda_\nu=2^{\ell_\nu},  \qquad  \ell_\nu\in\mathbb{N},  \qquad  \nu\geq1,
\end{equation*}
with the following properties.

For $1\leq j\leq m_{\nu }$, define 
\begin{equation}
R_{\nu ,j}=Q^{j},\qquad \alpha _{\nu ,j}=\frac{j}{4m_{\nu }},
\label{eq:1.27}
\end{equation}%
and 
\begin{equation}
H_{\nu ,j}=\bigcup_{k=R_{\nu ,j}}^{R_{\nu ,j}+R_{\nu ,j}/100-1}\left[
\lambda _{\nu }(k+\alpha _{\nu ,j}),\,\lambda _{\nu }\left( k+\alpha _{\nu
,j}+\frac{a_{\nu }}{100}\right) \right] .  \label{eq:1.28}
\end{equation}%
Put 
\begin{equation}
H_{\nu }=\bigcup_{j=1}^{m_{\nu }}H_{\nu ,j},\qquad H=\bigcup_{\nu
=1}^{\infty }H_{\nu }.  \label{eq:1.29}
\end{equation}%
The parameters $\lambda _{\nu }$ may be chosen so that 
\begin{equation}
\lambda _{\nu +1}Q>4\frac{101}{100}\lambda _{\nu }Q^{m_{\nu }},\qquad \nu
\geq 1,  \label{eq:1.30}
\end{equation}%
and, upon defining 
\begin{equation}
E_{0}=0,\qquad E_{\nu -1}=\sum_{\mu =1}^{\nu -1}a_{\mu }^{-1/\gamma }|H_{\mu
}|,\qquad \nu \geq 2,  \label{eq:1.31}
\end{equation}%
one has 
\begin{equation}
DE_{\nu -1}\leq \frac{c_{\nu }}{8\sqrt{L_{\nu }}}\frac{\lambda _{\nu }a_{\nu
}^{\,1-1/\gamma }Q}{10000},\qquad \nu \geq 1.  \label{eq:1.32}
\end{equation}

Define 
\begin{equation}
h(r)=\sum_{\nu =1}^{\infty }a_{\nu }^{-1/\gamma }\mathbf{1}_{H_{\nu
}}(r),\qquad r>0.  \label{eq:1.33}
\end{equation}%
Then $h$ is a nonnegative measurable function and 
\begin{equation}
\Vert h\Vert _{\Delta _{\gamma }}\leq \Bigl(\frac{4}{10000}\Bigr)^{1/\gamma
}.  \label{eq:1.34}
\end{equation}%
Moreover, for every $\nu \geq 1$ and $1\leq j\leq m_{\nu }$, 
\begin{equation}
|H_{\nu ,j}|=\frac{\lambda _{\nu }a_{\nu }R_{\nu ,j}}{10000},
\label{eq:1.35}
\end{equation}%
and 
\begin{equation}
H_{\nu ,j}\subset \left[ \lambda _{\nu }R_{\nu ,j},\,\frac{101}{100}\lambda
_{\nu }R_{\nu ,j}\right] .  \label{eq:1.36}
\end{equation}%
The sets 
\begin{equation*}
H_{\nu ,j},\qquad \nu \geq 1,\quad 1\leq j\leq m_{\nu },
\end{equation*}%
are pairwise disjoint. In addition, 
\begin{equation}
\int_{H_{\nu ,j}}h(r)\,\mathrm{d}r=\frac{\lambda _{\nu }a_{\nu
}^{\,1-1/\gamma }R_{\nu ,j}}{10000}.  \label{eq:1.37}
\end{equation}
\end{lem}

\begin{proof}
		We first choose the sequence \(\{\lambda_\nu\}\) recursively.
		
		Set \(E_0=0\). Choose \(\lambda_1\) to be any positive integral
		power of \(2\). Suppose that
		\[
		\lambda_1,\ldots,\lambda_{\nu-1}
		\]
		have already been chosen. Since \(E_{\nu-1}\) in
		\eqref{eq:1.31} is finite, we may choose an integral power
		of \(2\), \(\lambda_\nu\), so that
		\begin{equation}
			\lambda_\nu Q
			>
			4\frac{101}{100}
			\lambda_{\nu-1}Q^{m_{\nu-1}}
			\label{eq:1.38}
		\end{equation}
		and
		\[
		DE_{\nu-1}
		\leq
		\frac{c_\nu}{8\sqrt{L_\nu}}
		\frac{
			\lambda_\nu
			a_\nu^{\,1-1/\gamma}Q
		}{10000}.
		\]
		This proves that the sequence may be chosen to satisfy
		\eqref{eq:1.30}--\eqref{eq:1.32}.
		
		We now establish the  properties of the sets
		\(H_{\nu,j}\). For fixed \(\nu\) and \(j\), the set
		\(H_{\nu,j}\) is the union of exactly
		\(R_{\nu,j}/100\) disjoint intervals. Each of these intervals has length
		\(
		\frac{\lambda_\nu a_\nu}{100}.
		\)
		Therefore,
		\begin{align*}
			|H_{\nu,j}|
			&=
			\frac{R_{\nu,j}}{100}
			\frac{\lambda_\nu a_\nu}{100}
			=
			\frac{
				\lambda_\nu a_\nu R_{\nu,j}
			}{10000}.
		\end{align*}
		This proves \eqref{eq:1.35}.
		
		Notice that the left endpoint of the first interval in \(H_{\nu,j}\) is
		\[
		\lambda_\nu
		(R_{\nu,j}+\alpha_{\nu,j})
		\geq
		\lambda_\nu R_{\nu,j}
		\]
		while the right endpoint of the last interval is
		\[
		\lambda_\nu
		\left(
		R_{\nu,j}
		+
		\frac{R_{\nu,j}}{100}
		-1
		+
		\alpha_{\nu,j}
		+
		\frac{a_\nu}{100}
		\right).
		\]
		Since
		\[
		\alpha_{\nu,j}\leq\frac14
		\qquad\text{and}\qquad
		\frac{a_\nu}{100}<\frac1{100},
		\]
		we have
		\[
		-1
		+
		\alpha_{\nu,j}
		+
		\frac{a_\nu}{100}
		<0.
		\]
		Hence
		\[
		R_{\nu,j}
		+
		\frac{R_{\nu,j}}{100}
		-1
		+
		\alpha_{\nu,j}
		+
		\frac{a_\nu}{100}
		<
		\frac{101}{100}R_{\nu,j}.
		\]
		This proves \eqref{eq:1.36}.
		
		We next prove pairwise disjointness. For
		\(1\leq i<j\leq m_\nu\), we have
		\begin{align*}
		\lambda_\nu R_{\nu,j}=\lambda_\nu\, R_{\nu,i}\, R_{\nu,j-i}>\frac{101}{100}\lambda_\nu R_{\nu,i}.
		\end{align*}
		Therefore, the sets \(H_{\nu,1},\ldots,H_{\nu,m_\nu}\) are pairwise
		disjoint.
		
		By \eqref{eq:1.30} and \eqref{eq:1.36}, we have
		\begin{align*}
			\inf H_{\nu+1,1}
			&\geq
			\lambda_{\nu+1}Q\\
			&>
			4\frac{101}{100}
			\lambda_\nu Q^{m_\nu}\\
			&>
			4\sup H_{\nu,m_\nu}.
		\end{align*}
		Therefore every set belonging to stage \(\nu+1\) lies strictly
		to the right of every set belonging to stage \(\nu\). It follows
		by induction that all sets \(H_{\nu}\) are pairwise disjoint and so are \(H_{\nu,j}\).
		
		Consequently, the series in \eqref{eq:1.33} contains at most one
		nonzero term at every \(r>0\). Hence \(h\) is well defined,
		measurable, and nonnegative.
		
		We now prove the \(\Delta_\gamma\)-estimate. Suppose that \(a\in [2^k,2^{k+1}]\cap H_{\nu}\), \(b\in [2^k,2^{k+1}]\cap H_{\mu}\) and \(\nu>\mu\). Then 
		\[
		2\geq \frac{a}{b}>\frac{\lambda_{\nu} Q}{\frac{101}{100}\lambda_{\mu}\,Q^{m_{\mu}}}\geq 
		\frac{\lambda_{\mu+1} Q}{\frac{101}{100}\lambda_{\mu}\,Q^{m_{\mu}}}>4.
		\]
		Hence, \([2^k,2^{k+1}]\) intersects at most one \(H_{\nu}\). Now, suppose that \(a\in [2^k,2^{k+1}]\cap H_{\nu,j}\), \(b\in [2^k,2^{k+1}]\cap H_{\nu,i}\) and \(j>i\). Then 
		\[
		2\geq \frac{a}{b}>\frac{\lambda_{\nu} Q^j}{\frac{101}{100}\lambda_{\nu}\,Q^{i}}>2.
		\]
		Therefore every dyadic interval
		\[
		[2^k,2^{k+1}],
		\qquad
		k\in\mathbb Z,
		\]
		meets at most one of the sets \(H_{\nu,j}\).
		
		Suppose that \([2^k,2^{k+1}]\) meets \(H_{\nu,j}\). Since
		\(h(r)=a_\nu^{-1/\gamma}\) on \(H_{\nu,j}\), we have
		\begin{align}
			\int_{2^k}^{2^{k+1}}
			|h(r)|^\gamma\frac{\mathrm dr}{r}
			&\leq
			a_\nu^{-1}
			\int_{H_{\nu,j}}\frac{\mathrm dr}{r}
			\nonumber\\
			&\leq
			a_\nu^{-1}
			\frac{|H_{\nu,j}|}
			{\lambda_\nu R_{\nu,j}}.
			\label{eq:1.39}
		\end{align}
		By \eqref{eq:1.35},
		\[
		a_\nu^{-1}
		\frac{|H_{\nu,j}|}
		{\lambda_\nu R_{\nu,j}}
		=
		a_\nu^{-1}
		\frac{
			\lambda_\nu a_\nu R_{\nu,j}
		}{
			10000\lambda_\nu R_{\nu,j}
		}
		=
		\frac1{10000}.
		\]
		Thus
		\[
		\int_{2^k}^{2^{k+1}}
		|h(r)|^\gamma\frac{\mathrm dr}{r}
		\leq
		\frac1{10000}
		\]
		for every \(k\in\mathbb Z\). If \(2^K\le R<2^{K+1}\), then
		\[
		\frac1R\int_0^R|h|^\gamma\,\mathrm dt
		\leq\frac1R\sum_{k\le K}2^{k+1}\int_{2^k}^{2^{k+1}}|h|^\gamma\frac{\mathrm dt}{t}
		\leq\frac{2^{K+2}}{10000R}\leq\frac4{10000},
		\]
		which proves \eqref{eq:1.34}.
		
		Finally, on \(H_{\nu,j}\) one has
		\(h(r)=a_\nu^{-1/\gamma}\). Therefore, by
		\eqref{eq:1.35},
		\begin{align*}
			\int_{H_{\nu,j}}h(r)\,\mathrm dr
			&=
			a_\nu^{-1/\gamma}|H_{\nu,j}|\\
			&=
			a_\nu^{-1/\gamma}
			\frac{
				\lambda_\nu a_\nu R_{\nu,j}
			}{10000}\\
			&=
			\frac{
				\lambda_\nu
				a_\nu^{\,1-1/\gamma}
				R_{\nu,j}
			}{10000}.
		\end{align*}
		This proves \eqref{eq:1.37} and completes the proof.
	\end{proof} 
We next construct the needed test functions.

Choose functions $\psi,\chi\in C^\infty_c(\mathbb{R})$ satisfying  
\begin{equation}
0\leq\psi\leq1, \qquad \func{supp}(\psi)\subset(0,1), \qquad \psi(s)=1 \quad%
\text{for }s\in[1/4,3/4],  \label{eq:1.40}
\end{equation}
and  
\begin{equation}
0\leq\chi\leq1, \qquad \chi(s)=1 \quad\text{for }|s|\leq2, \qquad \func{supp}%
(\chi)\subset[-3,3].  \label{eq:1.41}
\end{equation}

For every $\nu \geq 1$, define the function 
\begin{equation}
\Phi _{\nu }(s)=\sum_{\ell \in \mathbb{Z}}\psi \left( \frac{s-\ell }{a_{\nu }%
}\right) .  \label{eq:1.42}
\end{equation}%
It can be observed that the supports of the summands are pairwise disjoint.
In particular, 
\begin{equation}
\Phi _{\nu }(s)=1\quad \text{if}\quad s\in \bigcup_{\ell \in \mathbb{Z}}%
\left[ \ell +\frac{a_{\nu }}{4},\ell +\frac{3a_{\nu }}{4}\right] ,
\label{eq:1.43}
\end{equation}%
and 
\begin{equation}
\Phi _{\nu }(s)=0\quad \text{if}\quad s\notin \bigcup_{\ell \in \mathbb{Z}%
}(\ell ,\ell +a_{\nu }).  \label{eq:1.44}
\end{equation}

Now, for $x\in \mathbb{R}^{2}$, write 
\begin{equation*}
x_{\nu ,\parallel }=x\cdot v_{\nu },\qquad x_{\nu ,\perp }=x\cdot v_{\nu
}^{\perp }.
\end{equation*}%
Let 
\begin{equation}
N_{\nu }=100Q^{m_{\nu }},\qquad W_{\nu }=2^{-\nu -8}\lambda _{\nu }Q.
\label{eq:1.45}
\end{equation}%
Define 
\begin{equation}
f_{\nu }(x)=\Phi _{\nu }\left( \frac{x_{\nu ,\parallel }}{\lambda _{\nu }}%
\right) \chi \left( \frac{x_{\nu ,\parallel }}{\lambda _{\nu }N_{\nu }}%
\right) \chi \left( \frac{x_{\nu ,\perp }}{W_{\nu }}\right) .
\label{eq:1.46}
\end{equation}

For $1\leq j\leq m_\nu$, define  
\begin{equation}
S_{\nu,j} = \bigcup_{\ell=-N_\nu}^{N_\nu-1} \left\{ x\in\mathbb{R}^2: 
\begin{array}{l}
\displaystyle \frac{x_{\nu,\parallel}}{\lambda_\nu} \in \ell+\alpha_{\nu,j}
+ \left[ \frac{a_\nu}{3}, \frac{2a_\nu}{5} \right], \\[3mm] 
|x_{\nu,\perp}|\leq W_\nu%
\end{array}
\right\}.  \label{eq:1.47}
\end{equation}

\begin{lem}
\label{lem:geometric-interaction}  For every $\nu\geq1$, the function $f_\nu$
belongs to  $C^\infty_c(\mathbb{R}^2)$, satisfies $0\leq f_\nu\leq1$, and  
\begin{equation}
\|f_\nu\|_{L^p(\mathbb{R}^2)} \leq \left( 48a_\nu\lambda_\nu N_\nu W_\nu
\right)^{1/p}.  \label{eq:1.48}
\end{equation}

The sets  
\begin{equation*}
S_{\nu,1},\ldots,S_{\nu,m_\nu}  
\end{equation*}
are pairwise disjoint, and  
\begin{equation}
\left| \bigcup_{j=1}^{m_\nu}S_{\nu,j} \right| = \frac{ \lambda_\nu N_\nu
W_\nu }{375}.  \label{eq:1.49}
\end{equation}

Moreover, for every $1\leq j\leq m_\nu$, every  $x\in S_{\nu,j}$, and every $%
r\in H_{\nu,j}$, one has  
\begin{equation}
\int_{\mathbb{S}^1} f_\nu(x-r\theta)\Omega(\theta) \,\mathrm{d}%
\sigma(\theta) = \frac{c_\nu}{2\sqrt{L_\nu}}.  \label{eq:1.50}
\end{equation}

More generally, if $x\in S_{\nu,j}$ and $r\in H_\nu$, then  
\begin{equation}
\left| \int_{\mathbb{S}^1} f_\nu(x-r\theta)\Omega(\theta) \,\mathrm{d}%
\sigma(\theta) \right| \leq \frac{c_\nu}{\sqrt{L_\nu}}.  \label{eq:1.51}
\end{equation}
For arbitrary $x\in\mathbb{R}^2$ and $r>0$, one has  
\begin{equation}
\left| \int_{\mathbb{S}^1} f_\nu(x-r\theta)\Omega(\theta) \,\mathrm{d}%
\sigma(\theta) \right| \leq D.  \label{eq:1.52}
\end{equation}
\end{lem}

\begin{proof}
		The function \(\Phi_\nu\) is smooth and \(1\)-periodic. Hence
		\(f_\nu\in C^\infty_c(\mathbb R^2)\). It is also clear from
		\eqref{eq:1.40}--\eqref{eq:1.46} that
		\[
		0\leq f_\nu\leq1.
		\]
		
		We first estimate its support. By \eqref{eq:1.46}, we have
		\[
		x_{\nu,\parallel}\in \bigcup_{l=-3N_{\nu}}^{3N_{\nu}-1}(\lambda_{\nu}\ell,\lambda_{\nu}(\ell+a_\nu)),\qquad	|x_{\nu,\perp}|
		\leq3W_\nu.
		\]
		Since \(\{v_\nu,v_\nu^\perp\}\) is an orthonormal basis, the map \(Tx=(x_{\nu,\parallel},x_{\nu,\perp})\) is a linear isometry and hence
		\[
		|\operatorname{supp}(f_\nu)|=|T(\operatorname{supp}(f_\nu))|
		\leq
		48a_\nu\lambda_\nu N_\nu W_\nu.
		\]
		Because \(0\leq f_\nu\leq1\), it follows that
		\[
		\|f_\nu\|_{L^p(\mathbb R^2)}^p
		\leq
		48a_\nu\lambda_\nu N_\nu W_\nu.
		\]
		This proves \eqref{eq:1.48}.
		
		We next study the sets \(S_{\nu,j}\). For fixed \(j\), the set
		\(S_{\nu,j}\) consists of \(2N_\nu\) disjoint rectangles in the
		\((v_\nu,v_\nu^\perp)\)-coordinates. Therefore,
		\begin{equation}
			|S_{\nu,j}|
			=
			2N_\nu
			\frac{\lambda_\nu a_\nu}{15}
			2W_\nu
			=
			\frac{
				4a_\nu\lambda_\nu N_\nu W_\nu
			}{15}.
			\label{eq:1.53}
		\end{equation}
		
		Let $j\neq k$. Suppose that
		\[
		x\in S_{\nu,j}\cap S_{\nu,k}.
		\]
		Then there exist
		\[
		\ell,\ell'\in\{-N_\nu,\ldots,N_\nu-1\}
		\]
		and
		\[
		r,s\in
		\left[
		\frac{a_\nu}{3},
		\frac{2a_\nu}{5}
		\right]
		\]
		such that
		\[
		\frac{x_{\nu,\parallel}}{\lambda_\nu}
		=
		\ell+\alpha_{\nu,j}+r
		=
		\ell'+\alpha_{\nu,k}+s.
		\]
		Since
		\(
		\alpha_{\nu,j}=\frac{j}{4m_\nu},
		\)
		we obtain
		\[
		\ell-\ell'
		=
		\frac{k-j}{4m_\nu}+(s-r).
		\]
		Moreover, we have
		\[
		|s-r|
		\le
		\frac{2a_\nu}{5}-\frac{a_\nu}{3}
		=
		\frac{a_\nu}{15}
		=
		\frac{1}{1500m_\nu}.
		\]
		Since $j\neq k$, it follows that
		\[
		|\ell-\ell'|
		\ge
		\frac{|k-j|}{4m_\nu}-|s-r|
		\ge
		\frac{1}{4m_\nu}-\frac{1}{1500m_\nu}
		>0.
		\]
		On the other hand, since $1\le j,k\le m_\nu$, we obtain
		\[
		|\ell-\ell'|
		\le
		\frac{|k-j|}{4m_\nu}+|s-r|
		\le
		\frac{m_\nu-1}{4m_\nu}
		+
		\frac{1}{1500m_\nu}
		<
		\frac14+\frac1{1500}
		<1.
		\]
		Therefore
		\[
		0<|\ell-\ell'|<1,
		\]
		which is impossible because $\ell-\ell'\in\mathbb Z$. Hence
		\[
		S_{\nu,j}\cap S_{\nu,k}=\varnothing
		\qquad\text{whenever }j\neq k.
		\]
	
	 Using \eqref{eq:1.53} and the fact that
		\(m_\nu a_\nu=1/100\), we obtain
		\begin{align*}
			\left|
			\bigcup_{j=1}^{m_\nu}S_{\nu,j}
			\right|
			&=
			\sum_{j=1}^{m_\nu}|S_{\nu,j}|\\
			&=
			\frac{
				4m_\nu a_\nu
				\lambda_\nu N_\nu W_\nu
			}{15}\\
			&=
			\frac{
				\lambda_\nu N_\nu W_\nu
			}{375}.
		\end{align*}
		This proves \eqref{eq:1.49}.
		
		We now prove the angular identities. Fix
		\(1\leq j\leq m_\nu\), \(x\in S_{\nu,j}\), and
		\(r\in H_{\nu,j}\). Then
		\begin{equation}
			\frac{x_{\nu,\parallel}}{\lambda_\nu}
			=
			\ell+\alpha_{\nu,j}+s
			\label{eq:1.54}
		\end{equation}
		for some integer $-N_\nu\leq\ell\leq N_\nu-1$  and  some $\frac{a_\nu}{3}
		\leq s\leq
		\frac{2a_\nu}{5}$.
		Also,
		\begin{equation}
			\frac r{\lambda_\nu}
			=
			k+\alpha_{\nu,j}+u
			\label{eq:1.55}
		\end{equation}
		for some integer
		\[
		R_{\nu,j}
		\leq k\leq
		R_{\nu,j}+\frac{R_{\nu,j}}{100}-1
		\]
		and some $0\leq u\leq\frac{a_\nu}{100}.$  Let \(\theta\in C_\nu^+\). By
		\eqref{eq:1.9}--\eqref{eq:1.10},
		\[
		|\theta\cdot v_\nu^\perp|
		\leq\varepsilon_\nu,
		\qquad
		0\leq
		1-\theta\cdot v_\nu
		\leq
		\frac{\varepsilon_\nu^2}{2}.
		\]
		By \eqref{eq:1.36} and \eqref{eq:1.12}, we obtain
		\begin{align}
			0
			&\leq
			\frac r{\lambda_\nu}
			\left(
			1-\theta\cdot v_\nu
			\right)
			\nonumber\\
			&\leq
			\frac{101}{100}
			Q^{m_\nu}
			\frac{\varepsilon_\nu^2}{2}
			\nonumber\\
			&<
			\frac{a_\nu}{100}.
			\label{eq:1.56}
		\end{align}
		
		Using \eqref{eq:1.54}--\eqref{eq:1.55}, we have
		\begin{align*}
			\frac{
				(x-r\theta)_{\nu,\parallel}
			}{\lambda_\nu}
			&=
			\ell-k+s-u
			+
			\frac r{\lambda_\nu}
			\left(
			1-\theta\cdot v_\nu
			\right).
		\end{align*}
		Moreover,
		\[
		s-u+
		\frac r{\lambda_\nu}
		\left(
		1-\theta\cdot v_\nu
		\right)
		\geq
		\frac{a_\nu}{3}
		-
		\frac{a_\nu}{100}
		>
		\frac{a_\nu}{4},
		\]
		while, by \eqref{eq:1.56}, we have 
		\[
		s-u+
		\frac r{\lambda_\nu}
		\left(
		1-\theta\cdot v_\nu
		\right)
		\leq
		\frac{2a_\nu}{5}
		+
		\frac{a_\nu}{100}
		<
		\frac{3a_\nu}{4}.
		\]
		Hence \eqref{eq:1.43} gives
		\begin{equation}
			\Phi_\nu\left(
			\frac{
				(x-r\theta)_{\nu,\parallel}
			}{\lambda_\nu}
			\right)
			=
			1.
			\label{eq:1.57}
		\end{equation}
		
		Since \(x\in S_{\nu,j}\), one has
		\[
		|x_{\nu,\parallel}|
		\leq
		\lambda_\nu N_\nu.
		\]
		Also,
		\[
		r
		\leq
		\frac{101}{100}
		\lambda_\nu Q^{m_\nu}
		=
		\frac{101}{10000}
		\lambda_\nu N_\nu.
		\]
		Therefore,
		\[
		|(x-r\theta)_{\nu,\parallel}|
		\leq
		|x_{\nu,\parallel}|+r
		<
		2\lambda_\nu N_\nu.
		\]
		Thus
		\begin{equation}
			\chi\left(
			\frac{
				(x-r\theta)_{\nu,\parallel}
			}{\lambda_\nu N_\nu}
			\right)
			=
			1.
			\label{eq:1.58}
		\end{equation}
		
		Furthermore, by \eqref{eq:1.12} and \eqref{eq:1.45}, we obtain
		\begin{align*}
			r|\theta\cdot v_\nu^\perp|
			&\leq
			\frac{101}{100}
			\lambda_\nu Q^{m_\nu}\varepsilon_\nu\\
			&=
			\frac{101}{100}
			\lambda_\nu2^{-\nu-20}\\
			&<
			\frac{W_\nu}{100}.
		\end{align*}
		Since \(|x_{\nu,\perp}|\leq W_\nu\), it follows that
		\[
		|(x-r\theta)_{\nu,\perp}|
		<
		2W_\nu.
		\]
		Hence
		\begin{equation}
			\chi\left(
			\frac{
				(x-r\theta)_{\nu,\perp}
			}{W_\nu}
			\right)
			=
			1.
			\label{eq:1.59}
		\end{equation}
		Combining \eqref{eq:1.57}--\eqref{eq:1.59}, we obtain
		\begin{equation}
			f_\nu(x-r\theta)=1,
			\qquad
			\theta\in C_\nu^+.
			\label{eq:1.60}
		\end{equation}
		
		Now let \(\theta\in C_\nu^-\). By \eqref{eq:1.11},
		\[
		0\leq
		1+\theta\cdot v_\nu
		\leq
		\frac{\varepsilon_\nu^2}{2}.
		\]
		Therefore, as in \eqref{eq:1.56}, we get
		\begin{equation}
			0
			\leq
			\frac r{\lambda_\nu}
			\left(
			1+\theta\cdot v_\nu
			\right)
			<
			\frac{a_\nu}{100}.
			\label{eq:1.61}
		\end{equation}
		Using \eqref{eq:1.54}--\eqref{eq:1.55}, we obtain
		\begin{align*}
			\frac{
				(x-r\theta)_{\nu,\parallel}
			}{\lambda_\nu}
			&=
			\ell+k
			+
			2\alpha_{\nu,j}
			+
			s+u
			-
			\frac r{\lambda_\nu}
			\left(
			1+\theta\cdot v_\nu
			\right).
		\end{align*}
		Since
		\(
		2\alpha_{\nu,j}
		\geq
		\frac1{2m_\nu}
		=
		50a_\nu,
		\)
		we have
		\begin{align*}
			2\alpha_{\nu,j}
			+s+u
			-
			\frac r{\lambda_\nu}
			\left(
			1+\theta\cdot v_\nu
			\right)
			&\geq
			50a_\nu
			+
			\frac{a_\nu}{3}
			-
			\frac{a_\nu}{100}>
			a_\nu.
		\end{align*}
		On the other hand,
		\(
		2\alpha_{\nu,j}
		\leq\frac12,
		\)
		and hence
		\begin{align*}
			2\alpha_{\nu,j}
			+s+u
			-
			\frac r{\lambda_\nu}
			\left(
			1+\theta\cdot v_\nu
			\right)
			&\leq
			\frac12
			+
			\frac{2a_\nu}{5}
			+
			\frac{a_\nu}{100}<
			1.
		\end{align*}
		It follows from \eqref{eq:1.44} that
		\begin{equation}
			f_\nu(x-r\theta)=0,
			\qquad
			\theta\in C_\nu^-.
			\label{eq:1.62}
		\end{equation}
		
		We next exclude all the remaining angular arcs. Let
		\(\mu\neq\nu\) and
		\[
		\theta\in C_\mu^+\cup C_\mu^-.
		\]
		By \eqref{eq:1.8},
		\[
		|\theta\cdot v_\nu^\perp|
		\geq
		2^{-\nu-3}.
		\]
		The following argument requires only \(r\in H_\nu\). Indeed, by
		\eqref{eq:1.36},
		\(
		r\geq\lambda_\nu Q.
		\)
		Hence
		\[
		r|\theta\cdot v_\nu^\perp|
		\geq
		\lambda_\nu Q2^{-\nu-3}
		=
		32W_\nu.
		\]
		Since \(|x_{\nu,\perp}|\leq W_\nu\), we obtain
		\[
		|(x-r\theta)_{\nu,\perp}|
		\geq
		31W_\nu
		>
		3W_\nu.
		\]
		Therefore,
		\begin{equation}
			f_\nu(x-r\theta)=0
			\label{eq:1.63}
		\end{equation}
		whenever
		\[
		x\in S_{\nu,j},
		\qquad
		r\in H_\nu,
		\qquad
		\theta\in C_\mu^+\cup C_\mu^-,
		\qquad
		\mu\neq\nu.
		\]
		
		Since \(\Omega\) is supported on
		\[
		\bigcup_{\mu\geq1}
		(C_\mu^+\cup C_\mu^-),
		\]
		equations \eqref{eq:1.60}, \eqref{eq:1.62}, and
		\eqref{eq:1.63} imply
		\begin{align*}
			\int_{\mathbb S^1}
			f_\nu(x-r\theta)\Omega(\theta)
			\,\mathrm d\sigma(\theta)
			&=
			\int_{C_\nu^+}
			\Omega(\theta)\,\mathrm d\sigma(\theta)\\
			&=
			\frac{c_\nu}{2\sqrt{L_\nu}}.
		\end{align*}
		This proves \eqref{eq:1.50}.
		
		If \(x\in S_{\nu,j}\) and \(r\in H_\nu\), then
		\eqref{eq:1.63} cancels every angular pair except
		\(C_\nu^+\cup C_\nu^-\). Since \(0\leq f_\nu\leq1\),
		\begin{align*}
			\left|
			\int_{\mathbb S^1}
			f_\nu(x-r\theta)\Omega(\theta)
			\,\mathrm d\sigma(\theta)
			\right|
			&\leq
			\int_{C_\nu^+\cup C_\nu^-}
			|\Omega(\theta)|\,\mathrm d\sigma(\theta)\\
			&=
			\frac{c_\nu}{\sqrt{L_\nu}}.
		\end{align*}
		This proves \eqref{eq:1.51}.
		
		Finally, for arbitrary \(x\in\mathbb R^2\) and \(r>0\),
		\[
		\left|
		\int_{\mathbb S^1}
		f_\nu(x-r\theta)\Omega(\theta)
		\,\mathrm d\sigma(\theta)
		\right|
		\leq
		\|\Omega\|_{L^1(\mathbb S^1)}
		=
		D,
		\]
		which proves \eqref{eq:1.52}. The proof is complete.
	\end{proof} 
For $t>0$, define 
\begin{equation}
\mathcal{A}_{t}f(x)=\frac{2\pi }{t}\int_{0}^{t}\int_{\mathbb{S}%
^{1}}f(x-r\theta )\Omega (\theta )h(r)\,\mathrm{d}\sigma (\theta )\,\mathrm{d%
}r.  \label{eq:1.64}
\end{equation}%
By polar coordinates, 
\begin{equation}
\mu _{\Omega ,h}f(x)=\left( \int_{0}^{\infty }|\mathcal{A}_{t}f(x)|^{2}\frac{%
\mathrm{d}t}{t}\right) ^{1/2}.  \label{eq:1.65}
\end{equation}

For $\nu\geq1$ and $1\leq j\leq m_\nu$, let  
\begin{equation}
J_{\nu,j} = \left[ \frac{51}{50}\lambda_\nu R_{\nu,j}, \, \frac{41}{40}%
\lambda_\nu R_{\nu,j} \right].  \label{eq:1.66}
\end{equation}

\begin{lem}
\label{lem:stage-lower-bound}  There exists a constant $C_{p,\gamma,Q}>0$,
independent of  $\nu$, such that  
\begin{equation}
\frac{ \|\mu_{\Omega,h}f_\nu\|_{L^p(\mathbb{R}^2)} }{ \|f_\nu\|_{L^p(\mathbb{%
R}^2)} } \geq C_{p,\gamma,Q} c_\nu m_\nu^\delta  \label{eq:1.67}
\end{equation}
for every $\nu\geq1$. 
\end{lem}

\begin{proof}
		Fix \(\nu\geq1\), \(1\leq j\leq m_\nu\), and
		\(t\in J_{\nu,j}\).
		
	    If \(1\leq k\leq j\), then by
		\eqref{eq:1.36}, we get
		\[
		\sup H_{\nu,k}
		<
		\frac{101}{100}
		\lambda_\nu R_{\nu,k}
		\leq
		\frac{101}{100}
		\lambda_\nu R_{\nu,j}
		<
		\frac{51}{50}
		\lambda_\nu R_{\nu,j}
		\leq t.
		\]
		Thus
		\begin{equation}
			H_{\nu,k}\subset(0,t),
			\qquad
			1\leq k\leq j.
			\label{eq:1.68}
		\end{equation}
		
		If \(j<k\leq m_\nu\), then
		\[
		\inf H_{\nu,k}
		\geq
		\lambda_\nu R_{\nu,k}
		\geq
		Q\lambda_\nu R_{\nu,j}
		>
		\frac{41}{40}
		\lambda_\nu R_{\nu,j}
		\geq t.
		\]
		Hence
		\begin{equation}
			H_{\nu,k}\subset(t,\infty),
			\qquad
			j<k\leq m_\nu.
			\label{eq:1.69}
		\end{equation}
		
		By \eqref{eq:1.30} and \eqref{eq:1.36},
		we have
		\[
		\sup H_{\mu}
		<
		\frac14\lambda_\nu Q
		<
		t,
		\qquad
		\mu<\nu.
		\]
		Thus
		\begin{equation}
			H_\mu\subset(0,t),
			\qquad
			\mu<\nu.
			\label{eq:1.70}
		\end{equation}
		Similarly, we have
		\begin{equation}
			H_\mu\subset(t,\infty),
			\qquad
			\mu>\nu.
			\label{eq:1.71}
		\end{equation}
		
		Fix now \(x\in S_{\nu,j}\). By
		\eqref{eq:1.33} and
		\eqref{eq:1.68}--\eqref{eq:1.71}, we may write
		\begin{align}
			\mathcal A_t f_\nu(x)
			&=
			\frac{2\pi}{t}
			\sum_{\mu=1}^{\nu-1}
			a_\mu^{-1/\gamma}
			\int_{H_\mu}
			\int_{\mathbb S^1}
			f_\nu(x-r\theta)\Omega(\theta)
			\,\mathrm d\sigma(\theta)\,\mathrm dr
			\nonumber\\
			&\quad+
			\frac{2\pi}{t}
			a_\nu^{-1/\gamma}
			\sum_{k=1}^{j}
			\int_{H_{\nu,k}}
			\int_{\mathbb S^1}
			f_\nu(x-r\theta)\Omega(\theta)
			\,\mathrm d\sigma(\theta)\,\mathrm dr.
			\label{eq:1.72}
		\end{align}
		
	 By \eqref{eq:1.50}, we have
		\begin{align}
			M_{\nu,j}(t)
			&:=
			\frac{2\pi}{t}
			a_\nu^{-1/\gamma}
			\int_{H_{\nu,j}}
			\int_{\mathbb S^1}
			f_\nu(x-r\theta)\Omega(\theta)
			\,\mathrm d\sigma(\theta)\,\mathrm dr
			\nonumber\\
			&=
			\frac{2\pi}{t}
			a_\nu^{-1/\gamma}
			|H_{\nu,j}|
			\frac{c_\nu}{2\sqrt{L_\nu}}
			\nonumber\\
			&=
			\frac{\pi c_\nu}
			{t\sqrt{L_\nu}}
			a_\nu^{-1/\gamma}
			|H_{\nu,j}|.
			\label{eq:1.73}
		\end{align}
		Using \eqref{eq:1.35}, this becomes
		\begin{equation}
			M_{\nu,j}(t)
			=
			\frac{\pi c_\nu}
			{t\sqrt{L_\nu}}
			\frac{
				\lambda_\nu
				a_\nu^{\,1-1/\gamma}
				R_{\nu,j}
			}{10000}.
			\label{eq:1.74}
		\end{equation}
		
		By \eqref{eq:1.51},
		\begin{align}
			E_{\nu,j}^{(1)}(t)
			&:=
			\left|
			\frac{2\pi}{t}
			a_\nu^{-1/\gamma}
			\sum_{k=1}^{j-1}
			\int_{H_{\nu,k}}
			\int_{\mathbb S^1}
			f_\nu(x-r\theta)\Omega(\theta)
			\,\mathrm d\sigma(\theta)\,\mathrm dr
			\right|
			\nonumber\\
			&\leq
			\frac{2\pi}{t}
			a_\nu^{-1/\gamma}
			\frac{c_\nu}{\sqrt{L_\nu}}
			\sum_{k=1}^{j-1}|H_{\nu,k}|.
			\label{eq:1.75}
		\end{align}
		Dividing \eqref{eq:1.75} by \eqref{eq:1.73} and using
		\eqref{eq:1.35}, we obtain
		\begin{align}
			\frac{
				E_{\nu,j}^{(1)}(t)
			}{
				M_{\nu,j}(t)
			}
			&\leq
			2
			\frac{
				\sum_{k=1}^{j-1}|H_{\nu,k}|
			}{
				|H_{\nu,j}|
			}
			\nonumber\\
			&=
			2
			\frac{
				\sum_{k=1}^{j-1}R_{\nu,k}
			}{
				R_{\nu,j}
			}
			\nonumber\\
			&=
			2\sum_{\ell=1}^{j-1}Q^{-\ell}
			\nonumber\\
			&\leq
			\frac{2}{Q-1}
			<
			\frac14.
			\label{eq:1.76}
		\end{align}
		
		Next, by
		\eqref{eq:1.52} and the definition of \(E_{\nu-1}\),
		\begin{align}
			E_{\nu,j}^{(2)}(t)
			&:=
			\left|
			\frac{2\pi}{t}
			\sum_{\mu=1}^{\nu-1}
			a_\mu^{-1/\gamma}
			\int_{H_\mu}
			\int_{\mathbb S^1}
			f_\nu(x-r\theta)\Omega(\theta)
			\,\mathrm d\sigma(\theta)\,\mathrm dr
			\right|
			\nonumber\\
			&\leq
			\frac{2\pi D}{t}
			\sum_{\mu=1}^{\nu-1}
			a_\mu^{-1/\gamma}|H_\mu|
			\nonumber\\
			&=
			\frac{2\pi D E_{\nu-1}}{t}.
			\label{eq:1.77}
		\end{align}
		By \eqref{eq:1.32},
		\begin{align}
			E_{\nu,j}^{(2)}(t)
			&\leq
			\frac{2\pi}{t}
			\frac{c_\nu}{8\sqrt{L_\nu}}
			\frac{
				\lambda_\nu
				a_\nu^{\,1-1/\gamma}Q
			}{10000}
			\nonumber\\
			&=
			\frac{\pi c_\nu}
			{4t\sqrt{L_\nu}}
			\frac{
				\lambda_\nu
				a_\nu^{\,1-1/\gamma}Q
			}{10000}.
			\label{eq:1.78}
		\end{align}
		Comparing \eqref{eq:1.78} with \eqref{eq:1.74}, and using
		\(R_{\nu,j}=Q^j\geq Q\), we obtain
		\begin{equation}
			\frac{
				E_{\nu,j}^{(2)}(t)
			}{
				M_{\nu,j}(t)
			}
			\leq
			\frac{Q}{4R_{\nu,j}}
			\leq
			\frac14.
			\label{eq:1.79}
		\end{equation}
		
		Combining \eqref{eq:1.72},
		\eqref{eq:1.76}, and \eqref{eq:1.79}, we conclude that
		\begin{align}
			|\mathcal A_t f_\nu(x)|
			&\geq
			M_{\nu,j}(t)
			-
			E_{\nu,j}^{(1)}(t)
			-
			E_{\nu,j}^{(2)}(t)
			\nonumber\\
			&\geq
			\frac12M_{\nu,j}(t).
			\label{eq:1.80}
		\end{align}
		
		Since
		\[
		t
		\leq
		\frac{41}{40}
		\lambda_\nu R_{\nu,j},
		\]
		equations \eqref{eq:1.74} and \eqref{eq:1.80} give
		\begin{equation}
			|\mathcal A_t f_\nu(x)|
			\geq
			\frac{\pi}{20500}
			\frac{c_\nu}{\sqrt{L_\nu}}
			a_\nu^{\,1-1/\gamma}.
			\label{eq:1.81}
		\end{equation}
		This estimate holds for every
		\[
		x\in S_{\nu,j},
		\qquad
		t\in J_{\nu,j}.
		\]
		
		Using only the interval \(J_{\nu,j}\) in
		\eqref{eq:1.65}, we obtain
		\begin{align}
			\mu_{\Omega,h}f_\nu(x)
			&\geq
			\left(
			\int_{J_{\nu,j}}
			|\mathcal A_t f_\nu(x)|^2
			\frac{\mathrm dt}{t}
			\right)^{1/2}
			\nonumber\\
			&\geq
			\frac{\pi}{20500}
			\left[
			\log\left(
			\frac{205}{204}
			\right)
			\right]^{1/2}
			\frac{c_\nu}{\sqrt{L_\nu}}
			a_\nu^{\,1-1/\gamma}.
			\label{eq:1.82}
		\end{align}
		Thus \eqref{eq:1.82} holds for every
		\(
		x\in
		\bigcup_{j=1}^{m_\nu}S_{\nu,j}.
		\)
		By \eqref{eq:1.49},
		\begin{align}
			\|\mu_{\Omega,h}f_\nu\|_{L^p(\mathbb R^2)}
			&\geq
			\frac{\pi}{20500}
			\left[
			\log\left(
			\frac{205}{204}
			\right)
			\right]^{1/2}
			\frac{c_\nu}{\sqrt{L_\nu}}
			a_\nu^{\,1-1/\gamma}
			\left(
			\frac{
				\lambda_\nu N_\nu W_\nu
			}{375}
			\right)^{1/p}.
			\label{eq:1.83}
		\end{align}
		
		Combining \eqref{eq:1.83} with \eqref{eq:1.48}, we get
		\begin{align}
			\frac{
				\|\mu_{\Omega,h}f_\nu\|_{L^p(\mathbb R^2)}
			}{
				\|f_\nu\|_{L^p(\mathbb R^2)}
			}
			&\geq
			C_p
			\frac{c_\nu}{\sqrt{L_\nu}}
			a_\nu^{\,1-1/\gamma-1/p},
			\label{eq:1.84}
		\end{align}
		where
		\begin{equation}
			C_p
			=
			\frac{\pi}
			{20500(375\cdot48)^{1/p}}
			\left[
			\log\left(
			\frac{205}{204}
			\right)
			\right]^{1/2}.
			\label{eq:1.85}
		\end{equation}
		
		Since \(a_\nu=(100m_\nu)^{-1}\), we have
		\begin{equation}
			a_\nu^{\,1-1/\gamma-1/p}
			=
			100^{\,1/\gamma+1/p-1}
			m_\nu^{\,1/\gamma+1/p-1}.
			\label{eq:1.86}
		\end{equation}
		Also, by \eqref{eq:1.13},
		\[
		L_\nu\leq C_Qm_\nu.
		\]
		Therefore,
		\begin{equation}
			\frac1{\sqrt{L_\nu}}
			\geq
			\frac1{\sqrt{C_Q}}
			m_\nu^{-1/2}.
			\label{eq:1.87}
		\end{equation}
		Substituting \eqref{eq:1.86}--\eqref{eq:1.87} into
		\eqref{eq:1.84}, we obtain
		\begin{align*}
			\frac{
				\|\mu_{\Omega,h}f_\nu\|_{L^p(\mathbb R^2)}
			}{
				\|f_\nu\|_{L^p(\mathbb R^2)}
			}
			&\geq
			\frac{
				C_p100^{\,1/\gamma+1/p-1}
			}{
				\sqrt{C_Q}
			}
			c_\nu
			m_\nu^{\,1/\gamma+1/p-3/2}\\
			&=
			C_{p,\gamma,Q}
			c_\nu m_\nu^\delta,
		\end{align*}
		where
		\[
		C_{p,\gamma,Q}
		=
		\frac{
			C_p100^{\,1/\gamma+1/p-1}
		}{
			\sqrt{C_Q}
		}
		>0.
		\]
		This proves \eqref{eq:1.67}.
	\end{proof} 
We are now ready to prove Theorem \ref{thm:strong-sharpness-plane}.

\begin{proof}[Proof of Theorem \ref{thm:strong-sharpness-plane}]
		Let \(\Omega\) be the fixed angular kernel defined in
		\eqref{eq:1.16}, and let \(h\) be the fixed radial function
		defined in \eqref{eq:1.33}.
		
		By Lemma \ref{lem:fixed-angular-kernel}, the function \(\Omega\)
		is measurable and real valued on \(\mathbb S^1\), and it satisfies
		\begin{equation}
			\int_{\mathbb S^1}
			\Omega(\theta)\,\mathrm d\sigma(\theta)
			=
			0
			\label{eq:1.88}
		\end{equation}
		and
		\begin{equation}
			\int_{\mathbb S^1}
			|\Omega(\theta)|
			\left[
			\log\bigl(2+|\Omega(\theta)|\bigr)
			\right]^{1/2}
			\,\mathrm d\sigma(\theta)
			\leq1.
			\label{eq:1.89}
		\end{equation}
		
		By Lemma \ref{lem:fixed-radial-kernel}, the function \(h\) is
		nonnegative and measurable on \((0,\infty)\), and
		\begin{equation}
			\|h\|_{\Delta_\gamma}
			\leq
			\Bigl(\frac{4}{10000}\Bigr)^{1/\gamma}
			<
			\infty.
			\label{eq:1.90}
		\end{equation}
		
		It remains to prove that the fixed operator
		\(\mu_{\Omega,h}\) is not bounded on
		\(L^p(\mathbb R^2)\).
		
		For every \(\nu\geq1\), let \(f_\nu\) be the function defined in
		\eqref{eq:1.46}. By Lemma
		\ref{lem:geometric-interaction},
		\[
		f_\nu\in C^\infty_c(\mathbb R^2).
		\]
		Moreover, Lemma \ref{lem:stage-lower-bound} gives
		\begin{equation}
			\frac{
				\|\mu_{\Omega,h}f_\nu\|_{L^p(\mathbb R^2)}
			}{
				\|f_\nu\|_{L^p(\mathbb R^2)}
			}
			\geq
			C_{p,\gamma,Q}
			c_\nu m_\nu^\delta,
			\qquad
			\nu\geq1,
			\label{eq:1.91}
		\end{equation}
		where \(C_{p,\gamma,Q}>0\) is independent of \(\nu\).
		
		By \eqref{eq:1.4},
		\[
		c_\nu m_\nu^\delta
		\longrightarrow\infty
		\qquad\text{as }\nu\longrightarrow\infty.
		\]
		Consequently, \eqref{eq:1.91} implies
		\begin{equation}
			\frac{
				\|\mu_{\Omega,h}f_\nu\|_{L^p(\mathbb R^2)}
			}{
				\|f_\nu\|_{L^p(\mathbb R^2)}
			}
			\longrightarrow\infty
			\qquad\text{as }\nu\longrightarrow\infty.
			\label{eq:1.92}
		\end{equation}
	\end{proof}

By \eqref{eq:1.92}, $\mu_{\Omega,h}$ is not bounded on $L^p(\mathbb{R}^2)$.
This proves Theorem \ref{thm:strong-sharpness-plane}. Since $1<\gamma<2$ and 
$1<p<1+\frac{2-\gamma}{3\gamma-2}$ were arbitrary, Theorem \ref{Th003}
follows.

\vspace{.1in}

\section{Proof of Theorem \protect\ref{Th005}}

\label{sec:proof15}

\subsection{Some preliminary results}

\medskip

For $t>0$ let $\sigma_t=\sigma_{t,P,\Omega,h}$ be the measure on $\mathbb{R}%
^m$ defined by 
\begin{equation}  \label{s3:sigma}
\int_{\mathbb{R}^m}g(x)\,\mathrm{d}\sigma_t(x) = t^{-\rho} \int_{t/2<|u|\leq
t} g(P(u)) \frac{\Omega(u^{\prime })}{|u|^{\,n-\rho}} h(|u|)\,\mathrm{d}u,
\qquad u^{\prime }=\frac{u}{|u|},
\end{equation}
and put 
\begin{equation}  \label{s3:S}
S^\rho_{P,\Omega,h}f(x) = \left( \int_0^\infty |\sigma_t*f(x)|^2\,\frac{%
\mathrm{d}t}{t} \right)^{1/2}.
\end{equation}
By the annular decomposition and Minkowski's inequality, exactly as in \cite[%
(4.1)]{AQP}, 
\begin{equation}  \label{s3:annular}
M^\rho_{P,\Omega,h}f(x) \leq \frac{1}{1-2^{-\func{Re}\rho}}\,
S^\rho_{P,\Omega,h}f(x).
\end{equation}
Consequently, it suffices to prove the required estimate for $%
S^\rho_{P,\Omega,h}$.

We use the angular decomposition from \cite{ASP} (see also \cite[(4.7)--(4.9)]%
{AQP}). For $j\geq 1$, let 
\begin{equation*}
J_{j}=\left\{ \theta \in \mathbb{S}^{n-1}:2^{j}\leq |\Omega (\theta
)|<2^{j+1}\right\} ,\qquad b_{j}=\Omega \chi _{J_{j}},
\end{equation*}%
and set 
\begin{equation*}
I(\Omega )=\left\{ j\geq 1:\Vert b_{j}\Vert _{1}\geq 2^{-4j}\right\} .
\end{equation*}%
For $j\in I(\Omega )$, define 
\begin{equation*}
\Omega _{j}=\frac{1}{\Vert b_{j}\Vert _{1}}\left( b_{j}-\int_{\mathbb{S}%
^{n-1}}b_{j}\,\mathrm{d}\sigma \right) ,
\end{equation*}%
and put 
\begin{equation*}
\Omega _{0}=\Omega -\sum_{j\in I(\Omega )}\Vert b_{j}\Vert _{1}\Omega _{j}.
\end{equation*}%
Thus 
\begin{equation}
\Omega =\Omega _{0}+\sum_{j\in I(\Omega )}\Vert b_{j}\Vert _{1}\Omega _{j}.
\label{s3:dec}
\end{equation}%
Moreover, 
\begin{equation}
\int_{\mathbb{S}^{n-1}}\Omega _{j}\,\mathrm{d}\sigma =0\quad \bigl(j\in
I(\Omega )\cup \{0\}\bigr),\qquad \Vert \Omega _{j}\Vert _{1+1/j}\leq
2^{7},\qquad \Vert \Omega _{0}\Vert _{2}\leq 2^{2}.  \label{s3:props}
\end{equation}%
Since 
\begin{equation*}
j\log 2\leq \log \bigl(2+|\Omega (\theta )|\bigr),\qquad \theta \in J_{j},
\end{equation*}%
and the sets $J_{j}$ are pairwise disjoint, 
\begin{equation}
\sum_{j\in I(\Omega )}j^{1/\gamma }\Vert b_{j}\Vert _{1}\leq (\log
2)^{-1/\gamma }\Vert \Omega \Vert _{L(\log L)^{1/\gamma }}.  \label{s3:sum}
\end{equation}

To make it easier to follow our proofs, we list the statements from \cite%
{AQP} that will be used. For a polynomial mapping $\mathcal{Q}:\mathbb{R}%
^n\to\mathbb{R}^m$, $\Omega\in L^1(\mathbb{S}^{n-1})$, a radial function $%
g\ge0$ and $\varsigma>0$, set 
\begin{equation*}
\mathcal{M}_{\mathcal{Q},\Omega,g}F(x) = \sup_{t>0} t^{-\varsigma}
\int_{t/2<|u|\leq t} |F(x-\mathcal{Q}(u))| \frac{|\Omega(u^{\prime })|}{%
|u|^{\,n-\varsigma}} g(|u|)\,\mathrm{d}u . 
\end{equation*}
Unless stated otherwise, constants in the lemmas below depend only on the
indicated parameters, on $\varsigma$, and on the mapping $\mathcal{Q}$; if $%
\mathcal{Q}$ is odd, the dependence on $\mathcal{Q}$ is only through $\deg%
\mathcal{Q}$.

\begin{lem}[{\protect\cite[(3.22)]{AQP}}]
\label{s3:lemA} Let $\mathcal{Q}:\mathbb{R}^n\to\mathbb{R}^m$ be any
polynomial mapping, $\Omega\in L^1(\mathbb{S}^{n-1})$, $R>1$, $g\in\Delta_R(%
\mathbb{R}_+)$, and $R^{\prime }<u\le\infty$. Then 
\begin{equation*}
\|\mathcal{M}_{\mathcal{Q},\Omega,g}F\|_u \leq
C\,\|\Omega\|_1\|g\|_{\Delta_R}\|F\|_u , 
\end{equation*}
where $C$ is independent of $\Omega$, $g$ and the coefficients of $\mathcal{Q%
}$.
\end{lem}

\begin{lem}[{\protect\cite[Lemma~3.9, (3.26)]{AQP}}]
\label{s3:lemB} Let $\mathcal{Q}\in F(n,m)$, $1<q\le2$, $\Omega\in L^q(%
\mathbb{S}^{n-1})$, $1<\eta\le2$, and $g\in\Delta_\eta(\mathbb{R}_+)$. Then,
for every $1<u<\infty$, 
\begin{equation*}
\|\mathcal{M}_{\mathcal{Q},\Omega,g}F\|_u \leq
C_u\,(q-1)^{-1}(\eta-1)^{-1}\|\Omega\|_q\|g\|_{\Delta_\eta}\|F\|_u , 
\end{equation*}
where $C_u$ is independent of $\Omega$, $g$, $q$, $\eta$. If $\mathcal{Q}$
is odd, $C_u$ depends only on $u,n,m,\deg\mathcal{Q}$.
\end{lem}

\begin{lem}[{\protect\cite[Lemma~3.5]{AQP}}]
\label{s3:lemC} Let $N\in\mathbb{N}$, and let $\{\sigma^{(l)}_t:\ t>0,\ 0\le
l\le N\}$ be Borel measures on $\mathbb{R}^m$ with $\sigma^{(0)}_t=0$. Let $%
a_l\ge2$, $\alpha_l>0$, and let $L_l$ be linear maps ($1\le l\le N$).
Suppose that, for some $A>0$, all $k\in\mathbb{Z}$, all $\xi$ and all $1\le
l\le N$:

\begin{itemize}
\item[(i)] $\bigl(\int_{a_l^k}^{a_l^{k+1}}|\widehat{\sigma^{(l)}_t}(\xi)|^2%
\frac{\mathrm{d}t}{t}\bigr)^{1/2} \le CA\,|a_l^kL_l(\xi)|^{-\alpha_l/\log
a_l}$;

\item[(ii)] $\bigl(\int_{a_l^k}^{a_l^{k+1}}|\widehat{\sigma^{(l)}_t}(\xi)-%
\widehat{\sigma^{(l-1)}_t}(\xi)|^2\frac{\mathrm{d}t}{t}\bigr)^{1/2} \le
CA\,|a_l^kL_l(\xi)|^{\alpha_l/\log a_l}$;

\item[(iii)] for some $p_0\in(1,\infty)$ and arbitrary $\{g_k\}$, 

$\bigl\|%
\bigl(\sum_k\int_{a_l^k}^{a_l^{k+1}}|\sigma^{(l)}_t*g_k|^2\frac{\mathrm{d}t}{%
t}\bigr)^{1/2}\bigr\|_{p_0} \le CA\bigl\|\bigl(\sum_k|g_k|^2\bigr)^{1/2}%
\bigr\|_{p_0}$.
\end{itemize}

Then for $p\in(p_0,2]$ if $p_0\in(1,2]$ (and $p\in[2,p_0)$ if $p_0\ge 2$), 
\begin{equation*}
\Bigl\|\Bigl(\int_0^\infty|\sigma^{(N)}_t*f|^2\,\tfrac{\mathrm{d}t}{t}\Bigr)%
^{1/2}\Bigr\|_p \leq C_{p}\,A\,\|f\|_p , 
\end{equation*}
with $C_p$ independent of $A$ and of the maps $L_l$.
\end{lem}

\begin{lem}[{\protect\cite[Theorem~2.2, and (4.2)--(4.4) in its proof]{AQP}}]

\label{s3:lemD} Let $P\in F(n,m)$, $1<\gamma\le2$, $h\in\Delta_\gamma(
\mathbb{R}_+)$, and let $\Omega^{\prime} \in L^q(\mathbb{S}^{n-1})$, $1<q\le2$,
satisfy $\int\Omega^{\prime }\,\mathrm{d}\sigma=0$. Write $
P=P(0)+\sum_{l=1}^NP^l$ with $P^l\in F_{n,m,n_l}$ nonzero, $%
0<n_1<\dots<n_N=\deg P$, and let $\Phi_0=P(0)$, $\Phi_l=P(0)+\sum_{i\le l}P^i
$; put $\sigma^{(l)}_t=\sigma_{t,\Phi_l,\Omega^{\prime },h}$ and $%
\theta=2^{q^{\prime }\gamma^{\prime }}$. Then:

\begin{enumerate}
\item[(a)] $\sigma^{(0)}_t=0$ and each $\Phi_l\in F(n,m)$;

\item[(b)] the measures $\sigma^{(l)}_t$ satisfy hypotheses \textup{(i)--(ii)%
} of Lemma~\ref{s3:lemC} (estimates \cite[(4.2)--(4.4)]{AQP}) with $%
A=C(q-1)^{-1/2}(\gamma-1)^{-1/2}\|\Omega^{\prime }\|_q\|h\|_{\Delta_\gamma}$;

\item[(c)] for $2\le p<\infty$, $\|M^\rho_{P,\Omega^{\prime },h}f\|_p \le
C_p (q-1)^{-1/2}(\gamma-1)^{-1/2}\|\Omega^{\prime
}\|_q\|h\|_{\Delta_\gamma}\|f\|_p$, and for $1<p<2$ the same bound holds
with $(q-1)^{-1}(\gamma-1)^{-1}$ in place of $(q-1)^{-1/2}(\gamma-1)^{-1/2}$.
\end{enumerate}

In (b), (c) the constants are independent of $\Omega^{\prime },h,q$; if $P$
is odd they depend on $P$ only through $\deg P$. For $\gamma=2$, the bound
in (c) holds for $1<p<\infty$ and every polynomial mapping $P$, by \cite[%
Theorem~2.1]{AQP}.
\end{lem}

\begin{rem}
\label{s3:rem}  In the third line of  Theorem 2.4(b) in \cite{AQP}, the
constant $C_p$ is misstated as being independent of the coefficients of  $%
\{P_j\}$ before any conditions were attached to the polynomials.
\end{rem}

\subsection{The main estimate for one block}

\begin{prop}
\label{s3:prop} Let $P\in F(n,m)$, $1<\gamma\leq2$, and $h\in\Delta_\gamma(%
\mathbb{R}_+)$. Then, for every $1<p<\infty$, every $j\in I(\Omega)$, and
every $f\in\mathcal{S}(\mathbb{R}^m)$, 
\begin{equation}  \label{s3:block}
\|M^\rho_{P,\Omega_j,h}f\|_{L^p(\mathbb{R}^m)} \leq
C_{p,\varsigma,\gamma,P}\, j^{1/\gamma} \|h\|_{\Delta_\gamma} \|f\|_{L^p(%
\mathbb{R}^m)}.
\end{equation}
\end{prop}

\begin{proof}
Set
\[
H=\|h\|_{\Delta_\gamma},
\qquad
q_j=1+\frac1j.
\]
By \eqref{s3:props},
\[
\|\Omega_j\|_{q_j}\leq2^7,
\qquad
(q_j-1)^{-1/2}=j^{1/2}.
\]

If $2\leq p<\infty$, Lemma~\ref{s3:lemD} (that is,
\cite[Theorem~2.2]{AQP}) gives
\[
\|M^\rho_{P,\Omega_j,h}f\|_p
\leq
C_{p,\varsigma,\gamma,P}
j^{1/2}H\|f\|_p
\leq
C_{p,\varsigma,\gamma,P}
j^{1/\gamma}H\|f\|_p.
\]
If $\gamma=2$, \cite[Theorem~2.1]{AQP} gives the
same estimate for the full range $1<p<\infty$.

Thus it remains to consider
\[
1<\gamma<2,
\qquad
1<p<2.
\]

Choose
\begin{equation}\label{s3:s}
1<s<
\min\left\{
p,\frac{2\gamma}{3\gamma-2}
\right\},
\end{equation}
and set
\begin{equation}\label{s3:exps}
\kappa=\frac{\gamma}{2-\gamma},
\qquad
\kappa'=\frac{\gamma}{2(\gamma-1)},
\qquad
r=\left(\frac{s'}2\right)'=\frac{s}{2-s}.
\end{equation}
Then $\kappa'=\kappa/(\kappa-1)$, and \eqref{s3:s} gives
\begin{equation}\label{s3:r}
1<r<\kappa'.
\end{equation}

Put
\[
g=|h|^{2-\gamma}.
\]
Since
\[
(2-\gamma)\kappa=\gamma,
\]
we have
\begin{equation}\label{s3:g}
g\in\Delta_\kappa(\mathbb R_+),
\qquad
\|g\|_{\Delta_\kappa}=H^{2-\gamma}.
\end{equation}

We first obtain the maximal estimate needed below. Let $\mcq$ be
any one of the mappings $\Phi_1,\dots,\Phi_N$ of Lemma~\ref{s3:lemD}
(these are the partial mappings occurring in the proof of
\cite[Theorem~2.2]{AQP}); in particular, $\mcq\in F(n,m)$, and $\mcq$ is odd
if $P$ is. Write
$\mathcal M_{\mcq,j,g}=\mathcal M_{\mcq,\Omega_j,g}$. We claim that there exists
\begin{equation}\label{s3:lambda}
0<\lambda<\frac1\kappa
\end{equation}
such that
\begin{equation}\label{s3:max}
\|\mathcal M_{\mcq,j,g}F\|_r
\leq
C_{p,\varsigma,\gamma,P}\,
j^\lambda
H^{2-\gamma}\|F\|_r .
\end{equation}

To prove this, put
\[
G=\|g\|_{\Delta_\kappa}.
\]
Choose
\[
1<\eta<\min\{\kappa,2\}
\]
and decompose
\[
g=g_0+g_1,
\]
where
\[
g_0
=
g\,\chi_{\{g\leq Gj^{\eta/\kappa}\}},
\qquad
g_1
=
g\,\chi_{\{g>Gj^{\eta/\kappa}\}}.
\]
Choose $1<u<r$, and then choose $R>1$ so that $R'<u$.
Since
\[
\|g_0\|_{\Delta_R}
\leq
(\log2)^{1/R}Gj^{\eta/\kappa},
\]
Lemma~\ref{s3:lemA}, applied with radial
exponent $R$, gives
\begin{equation}\label{s3:max0}
\|\mathcal M_{\mcq,j,g_0}F\|_u
\leq
C\,Gj^{\eta/\kappa}\|F\|_u.
\end{equation}
Here we used
\[
\|\Omega_j\|_1
\leq
\|\Omega_j\|_{q_j}
\leq2^7.
\]

On the support of $g_1$,
\[
g^\eta
\leq
\bigl(Gj^{\eta/\kappa}\bigr)^{\eta-\kappa}g^\kappa.
\]
Hence
\[
\|g_1\|_{\Delta_\eta}
\leq
Gj^{\eta/\kappa-1}.
\]
Applying Lemma~\ref{s3:lemB}, with radial
exponent $\eta$, angular exponent $q_j$, and angular function
$|\Omega_j|$, we obtain
\begin{equation}\label{s3:max2}
\|\mathcal M_{\mcq,j,g_1}F\|_u
\leq
C\,j\|g_1\|_{\Delta_\eta}\|F\|_u
\leq
C\,Gj^{\eta/\kappa}\|F\|_u.
\end{equation}
Therefore
\begin{equation}\label{s3:max3}
\|\mathcal M_{\mcq,j,g}F\|_u
\leq
C\,Gj^{\eta/\kappa}\|F\|_u.
\end{equation}

On the other hand, since $g\in\Delta_\kappa$, another application
of Lemma~\ref{s3:lemA} gives, for every $v>\kappa'$,
\begin{equation}\label{s3:max4}
\|\mathcal M_{\mcq,j,g}F\|_v
\leq
C\,G\|F\|_v.
\end{equation}
Choose $v>\kappa'$. Interpolating \eqref{s3:max3} and
\eqref{s3:max4}, we obtain
\[
\|\mathcal M_{\mcq,j,g}F\|_r
\leq
C\,Gj^\lambda\|F\|_r,
\]
where
\[
\lambda
=
\frac{\eta}{\kappa}\vartheta,
\qquad
\vartheta
=
\frac{1/r-1/v}{1/u-1/v}.
\]
As
\[
u\downarrow1,
\qquad
v\downarrow\kappa',
\qquad
\eta\downarrow1,
\]
we have
\[
\lambda
\longrightarrow
\frac1r-\frac1{\kappa'}.
\]
Since $r>1$,
\[
\frac1r-\frac1{\kappa'}
<
1-\frac1{\kappa'}
=
\frac1\kappa.
\]
Thus $u,v,\eta$ may be chosen so that \eqref{s3:lambda} holds.
(By \eqref{s3:r}, $1/r-1/\kappa'>0$, so $\lambda>0$.)
Together with \eqref{s3:g}, this proves \eqref{s3:max}.

We next obtain the vector-valued estimate required in the
Littlewood--Paley argument. Set
\[
q_j'=j+1,
\qquad
\Theta_j=2^{q_j'\gamma'}.
\]
For the above mapping $\mcq$, let
\[
T_tF=\sigma_{t,\mcq,\Omega_j,h}*F,
\]
where the measure is defined as in \eqref{s3:sigma}, and denote the
adjoint of $T_t$ by $T_t^*$.

For every nonnegative function $w$, Cauchy--Schwarz in polar
coordinates gives
\begin{equation}\label{s3:cs}
\int_{\mathbb R^m}
w(y)|T_t^*F(y)|^2\,\mathrm dy
\leq
C H^\gamma
\int_{\mathbb R^m}
|F(x)|^2\,
\mathcal A_{t,\mcq,j,g}w(x)\,\mathrm dx,
\end{equation}
where
\[
\mathcal A_{t,\mcq,j,g}w(x)
=
t^{-\varsigma}
\int_{t/2<|u|\leq t}
|w(x-\mcq(u))|
\frac{|\Omega_j(u')|}{|u|^{\,n-\varsigma}}
g(|u|)\,\mathrm du.
\]
Indeed,
\[
\int_{t/2}^{t}|h(\tau)|^\gamma\,\frac{\mathrm d\tau}{\tau}
\leq
2H^\gamma,
\]
and $\|\Omega_j\|_1\leq2^7$; after the Cauchy--Schwarz
inequality, a change of variables gives \eqref{s3:cs}.

Let
\[
I_k=[\Theta_j^k,\Theta_j^{k+1}]
\]
and let $\{F_k(x,t)\}$ be finitely supported in $k$. Put
\[
G_k(x)
=
\int_{I_k}T_t^*F_k(\cdot,t)(x)\,\frac{\mathrm dt}{t}.
\]
Since $r=(s'/2)'$, scalar $L^{s'/2}$-duality,
Cauchy--Schwarz in $t$, \eqref{s3:cs}, and
$\mathcal A_{t,\mcq,j,g}w\leq\mathcal M_{\mcq,j,g}w$ give
\[
\begin{aligned}
\left\|
\left(\sum_k|G_k|^2\right)^{1/2}
\right\|_{s'}^2
&\leq
C(\log\Theta_j)H^\gamma
\int_{\mathbb R^m}
\sum_k\int_{I_k}
|F_k(x,t)|^2
\mathcal M_{\mcq,j,g}w(x)
\,\frac{\mathrm dt}{t}\,\mathrm dx
\\
&\leq
C(\log\Theta_j)
j^\lambda
H^2
\left\|
\left(
\sum_k\int_{I_k}
|F_k(\cdot,t)|^2\,\frac{\mathrm dt}{t}
\right)^{1/2}
\right\|_{s'}^2,
\end{aligned}
\]
where $w\geq0$, $\|w\|_r=1$, is chosen in the duality
argument and \eqref{s3:max} is used in the last step. Hence
\[
\left\|
\left(\sum_k|G_k|^2\right)^{1/2}
\right\|_{s'}
\leq
C(\log\Theta_j)^{1/2}
j^{\lambda/2}H
\left\|
\left(
\sum_k\int_{I_k}
|F_k(\cdot,t)|^2\,\frac{\mathrm dt}{t}
\right)^{1/2}
\right\|_{s'}.
\]
By duality,
\begin{equation}\label{s3:vv}
\left\|
\left(
\sum_k
\int_{\Theta_j^k}^{\Theta_j^{k+1}}
|\sigma_{t,\mcq,\Omega_j,h}*f_k|^2
\,\frac{\mathrm dt}{t}
\right)^{1/2}
\right\|_s
\leq
C j^{(1+\lambda)/2}H
\left\|
\left(\sum_k|f_k|^2\right)^{1/2}
\right\|_s,
\end{equation}
because
\[
\log\Theta_j
=
(j+1)\gamma'\log2
\leq
C_\gamma j.
\]
By \eqref{s3:lambda},
\begin{equation}\label{s3:expo}
\frac{1+\lambda}{2}
<
\frac12+\frac1{2\kappa}
=
\frac1\gamma.
\end{equation}

We now return to $P$. Form the mappings $\Phi_0,\dots,\Phi_N$ and the measures
$\sigma^{(l)}_t=\sigma_{t,\Phi_l,\Omega_j,h}$ as in Lemma~\ref{s3:lemD}. Since
$P\in F(n,m)$, each $\Phi_l$ belongs to $F(n,m)$, so \eqref{s3:vv} holds with
$\mcq=\Phi_l$ for every $1\le l\le N$. Moreover, by
\eqref{s3:props}, $\sigma^{(0)}_t=0$, since $\Phi_0$ is constant and $\Omega_j$ has mean zero.

With $q=q_j$ and $\theta=\Theta_j$, Lemma~\ref{s3:lemD} (the Fourier estimates
\cite[(4.3)--(4.4)]{AQP}, used in the proof of
\cite[Theorem~2.2]{AQP}) shows that hypotheses
\textup{(i)--(ii)} of Lemma~\ref{s3:lemC} hold with the factor
\[
C_{\,\varsigma,\gamma,P}\,j^{1/2}H.
\]
Estimate \eqref{s3:vv} gives hypothesis \textup{(iii)} of that lemma,
with $p_0=s$, with the factor
\[
C_{p,\varsigma,\gamma,P}\,
j^{(1+\lambda)/2}H.
\]
Since $\lambda>0$, all three hypotheses hold with the single
constant
\[
A
=
C_{p,\varsigma,\gamma,P}
j^{(1+\lambda)/2}H.
\]
Since $s<p<2$, Lemma~\ref{s3:lemC} yields
\[
\|S^\rho_{P,\Omega_j,h}f\|_p
\leq
C_{p,\varsigma,\gamma,P}
j^{(1+\lambda)/2}H\|f\|_p.
\]
By \eqref{s3:expo},
\[
\|S^\rho_{P,\Omega_j,h}f\|_p
\leq
C_{p,\varsigma,\gamma,P}
j^{1/\gamma}H\|f\|_p.
\]
Finally, the annular reduction \eqref{s3:annular} proves
\eqref{s3:block}. This completes the proof.
\end{proof}

\subsection{Conclusion of the proof}

\begin{proof}[Proof of Theorem \ref{Th005}]
   Let $f\in\mathcal S(\mathbb R^m)$. By the conventions stated after Theorem \ref{Th005} we may work with $H=\|h\|_{\Delta_\gamma}$.
By \eqref{s3:dec},
\[
\Omega
=
\Omega_0+
\sum_{j\in I(\Omega)}
\|b_j\|_1\Omega_j.
\]
Applying Minkowski's inequality, we obtain
\begin{equation}\label{s3:mink}
M^\rho_{P,\Omega,h}f(x)
\leq
M^\rho_{P,\Omega_0,h}f(x)
+
\sum_{j\in I(\Omega)}
\|b_j\|_1
M^\rho_{P,\Omega_j,h}f(x).
\end{equation}

By \eqref{s3:props},
\[
\int_{\mathbb S^{n-1}}\Omega_0\,\mathrm d\sigma=0,
\qquad
\|\Omega_0\|_2\leq2^2.
\]
Thus \cite[Theorem~2.2]{AQP}, with $q=2$, gives
\begin{equation}\label{s3:om0}
\|M^\rho_{P,\Omega_0,h}f\|_p
\leq
C_{p,\varsigma,\gamma,P}
H\|f\|_p,
\qquad
1<p<\infty.
\end{equation}
For $j\in I(\Omega)$, Proposition~\ref{s3:prop} gives
\begin{equation}\label{s3:omj}
\|M^\rho_{P,\Omega_j,h}f\|_p
\leq
C_{p,\varsigma,\gamma,P}
j^{1/\gamma}
H\|f\|_p.
\end{equation}

Taking $L^p$-norms in \eqref{s3:mink}, and using
\eqref{s3:om0}--\eqref{s3:omj}, we obtain
\[
\begin{aligned}
\|M^\rho_{P,\Omega,h}f\|_p
&\leq
C_{p,\varsigma,\gamma,P}
\left(
1+
\sum_{j\in I(\Omega)}
j^{1/\gamma}\|b_j\|_1
\right)
H\|f\|_p
\\
&\leq
C_{p,\varsigma,\gamma,P}
\left(
1+
\|\Omega\|_{L(\log L)^{1/\gamma}}
\right)
H\|f\|_p,
\end{aligned}
\]
where the last inequality follows from \eqref{s3:sum}. This proves \eqref{mainestimate}.
\end{proof}

\vspace{.2in}

\section{Proof of Theorem \protect\ref{Th004}(ii)}

\label{sec:proof14}

We now assume that $1<\gamma<2$ and $\alpha\gamma <1 $. Without loss of
generality we may also assume that $\alpha >0$.

The counterexample is obtained by modifying the one in Section 2 in two
ways: the height of $\Omega$ on each arc is governed by an exponent $\tau$
in place of $1/2$, and $\delta$ is replaced by a quantity $\eta$. We refer
freely to the equations of Section 2 and verify only what changes.
Throughout the rest of this section, 
\begin{equation}  \label{s4:params}
0<\varepsilon<\frac1\gamma,\qquad 1<p<\frac1{1-\varepsilon},\qquad
\tau:=\frac1\gamma-\varepsilon\in\Bigl(0,\frac1\gamma\Bigr),\qquad
\eta:=\varepsilon+\frac1p-1 .
\end{equation}
Note that $\eta>0$ and $\eta=\frac1\gamma+\frac1p-1-\tau$.

\begin{prop}
\label{s4:prop} Under \eqref{s4:params} there exist $\Omega $ on $\mathbb{S}%
^{1}$ with $\int_{\mathbb{S}^{1}}\Omega \,\mathrm{d}\sigma =0$ and $\int_{%
\mathbb{S}^{1}}|\Omega |\,[\log (2+|\Omega |)]^{\tau }\,\mathrm{d}\sigma
\leq 1$, and $h\in \Delta _{\gamma }(\mathbb{R}_{+})$, $h\geq 0$, such that $%
\mu _{\Omega ,h}$ is not bounded  on $L^{p}(\mathbb{R}^{2})$.
\end{prop}

Theorem \ref{Th004}(ii) follows directly from Proposition \ref{s4:prop} by
taking $\tau=\alpha $ in which case $\frac1{1-\varepsilon} =
(\alpha+1/\gamma^\prime)^{-1}$.

\begin{proof}[Proof of Proposition \ref{s4:prop}]

\

Choose $M>\max\{2,1/\eta\}$ and define $c_\nu,m_\nu,a_\nu,\beta_\nu,v_\nu,\varepsilon_\nu,L_\nu,C_\nu^\pm$ as in Lemma \ref{lem:parameter-sequences}. All of its conclusions remain valid, except that $c_\nu m_\nu^{\delta}\to\infty$ is replaced by
\begin{equation}\label{s4:c}
c_\nu m_\nu^{\eta}\ge2^{(M\eta-1)\nu}\to\infty .
\end{equation}

\medskip
 Define
\[
\Omega=\sum_{\nu\ge1}c_\nu\omega_\nu,\qquad
\omega_\nu=\frac{\pi}{2\varepsilon_\nu L_\nu^{\tau}}\bigl(\mathbf 1_{C_\nu^+}-\mathbf 1_{C_\nu^-}\bigr).
\]
As in Lemma \ref{lem:fixed-angular-kernel}, the arcs are disjoint, $\sigma(C_\nu^\pm)=\varepsilon_\nu/\pi$, $\int\Omega\,\mathrm d\sigma=0$, and
\begin{equation}\label{s4:int}
\int_{C_\nu^\pm}\Omega\,\mathrm d\sigma=\pm\frac{c_\nu}{2L_\nu^\tau},\qquad
D:=\|\Omega\|_{L^1}=\sum_\nu\frac{c_\nu}{L_\nu^\tau}<\infty
\end{equation}
(recall $L_\nu\ge1$ by \eqref{eq:1.13}). On $C_\nu^\pm$, $|\Omega|\le\pi/\varepsilon_\nu$, so $\log(2+|\Omega|)\le L_\nu$ and
\[
\int_{\mathbb S^1}|\Omega|[\log(2+|\Omega|)]^\tau\mathrm d\sigma
\le\sum_\nu 2\frac{\varepsilon_\nu}{\pi}\cdot\frac{\pi c_\nu}{2\varepsilon_\nu L_\nu^\tau}\cdot L_\nu^{\tau}=\sum_\nu c_\nu=1 .
\]

\medskip
In Lemma \ref{lem:fixed-radial-kernel}, $\Omega$ enters only through $D$ and \eqref{eq:1.32}; replace the latter by
\begin{equation}\label{s4:lam}
DE_{\nu-1}\le\frac{c_\nu}{8L_\nu^{\tau}}\cdot\frac{\lambda_\nu a_\nu^{1-1/\gamma}Q}{10000},
\end{equation}
which can still be achieved by taking $\lambda_\nu$ large. Define $h$ by \eqref{eq:1.33}; then $h\ge0$, $h\in\Delta_\gamma(\mathbb R_+)$ and \eqref{eq:1.35}--\eqref{eq:1.37} hold, since their proofs involve only $a_\nu,m_\nu,Q,\lambda_\nu$. The functions $f_\nu$ and the sets $S_{\nu,j}$ are defined by \eqref{eq:1.46}--\eqref{eq:1.47}. Their properties \eqref{eq:1.48}, \eqref{eq:1.49}, and \eqref{eq:1.57}--\eqref{eq:1.63} depend on $\Omega$ only through the supports $C_\mu^\pm$, so by \eqref{s4:int}, \eqref{eq:1.50}--\eqref{eq:1.51} become
\begin{equation}\label{s4:50}
\int_{\mathbb S^1}f_\nu(x-r\theta)\Omega(\theta)\,\mathrm d\sigma(\theta)=\frac{c_\nu}{2L_\nu^\tau}\qquad(x\in S_{\nu,j},\ r\in H_{\nu,j}),
\end{equation}
\begin{equation}\label{s4:51}
\Bigl|\int_{\mathbb S^1}f_\nu(x-r\theta)\Omega(\theta)\,\mathrm d\sigma(\theta)\Bigr|\le\frac{c_\nu}{L_\nu^\tau}\qquad(x\in S_{\nu,j},\ r\in H_\nu),
\end{equation}
while \eqref{eq:1.52} holds with the new $D$.

\medskip
Repeat the proof of Lemma \ref{lem:stage-lower-bound}, with $\sqrt{L_\nu}$ replaced by $L_\nu^\tau$, and \eqref{eq:1.50}, \eqref{eq:1.51}, \eqref{eq:1.32} by \eqref{s4:50}, \eqref{s4:51}, \eqref{s4:lam}. The error terms are again at most $\frac14M_{\nu,j}(t)$ each, since the common factor $c_\nu L_\nu^{-\tau}$ cancels in \eqref{eq:1.76} and \eqref{eq:1.79}. Thus \eqref{eq:1.84} becomes
\[
\frac{\|\mu_{\Omega,h}f_\nu\|_{L^p}}{\|f_\nu\|_{L^p}}\ge C_p\frac{c_\nu}{L_\nu^{\tau}}a_\nu^{1-1/\gamma-1/p}.
\]
Since $a_\nu=(100m_\nu)^{-1}$ and, by \eqref{eq:1.13}, $L_\nu^{-\tau}\ge C_Q^{-\tau}m_\nu^{-\tau}$, the right side is at least $C\,c_\nu m_\nu^{1/\gamma+1/p-1-\tau}=C\,c_\nu m_\nu^{\eta}$. By \eqref{s4:c}, the ratio tends to $\infty$ as $\nu\to\infty$, so $\mu_{\Omega,h}$ is not bounded on $L^p(\mathbb R^2)$.
\end{proof}

\vspace{.1in}

\noindent \textbf{Statements and Declarations}

\vspace{.05in}

\noindent \textbf{Data Availability:} This study does not involve any data.

\noindent \textbf{Competing Interests:} The authors declare no competing interests.




\end{document}